\documentclass[11pt]{article}
\usepackage{amsmath,amsthm,amssymb}
\usepackage[margin=1in]{geometry}
\usepackage{hyperref,url}
\numberwithin{equation}{section}

\theoremstyle{plain}
\newtheorem{theorem}{Theorem}[section]
\newtheorem{lemma}[theorem]{Lemma}
\newtheorem{proposition}[theorem]{Proposition}
\newtheorem{corollary}[theorem]{Corollary}

\theoremstyle{definition}
\newtheorem{definition}[theorem]{Definition}
\newtheorem{example}[theorem]{Example}

\theoremstyle{remark}
\newtheorem{remark}[theorem]{Remark}
\newtheorem{exe}{Exercise}

\newcommand{\be}{\begin{equation}}
\newcommand{\ee}{\end{equation}}
\newcommand{\C}{\mathbb{C}}
\newcommand{\R}{\mathbb{R}}

\newcommand{\K}{\mathcal{K}}
\newcommand{\h}{\mathcal{H}}

\DeclareMathOperator{\ini}{ini}

\DeclareMathOperator{\fin}{fin}

\begin{document}

\title{Real Spectral Theory}
\author{Arkadiusz Jadczyk\\[4pt]
\small Faculty of Physics and Astronomy, University of Wroc{\l}aw,\\
\small plac Maxa Borna 9, 50-204 Wroc{\l}aw, Poland\\
\small \href{mailto:ajadczyk@physics.org}{\texttt{ajadczyk@physics.org}}}
\date{\today}
\maketitle
\begin{abstract}We give a self-contained account of the spectral theorem for bounded
self-adjoint operators that holds, with the same proofs, in real and in
complex Hilbert spaces. Neither complexification nor Gelfand theory is used.
Following the elementary route of Lusternik and Sobolev, we first construct
the positive square root of a positive operator from the binomial series,
derive from it the polar decomposition and the positive and negative parts of
a self-adjoint operator, and define the resolution of the identity directly
from the kernels of the positive parts of $A-\lambda I$. The polynomial and
continuous functional calculus, the relation between the spectrum and the
resolution of the identity, spectral integrals, the spectral measure and the Borel functional
calculus follow; for the measure-theoretic steps we state the results and
refer to the literature. In the complex case all commutation statements hold
for antilinear as well as for linear operators. Two appendices show that the
completion of a real pre-Hilbert space is its dual, and prove the Cauchy
product theorem in Banach algebras.
\end{abstract}


\section{Introduction}\label{secintro}

\subsection{Background}\label{subsecbackground}

Quantum mechanics has spoken the language of complex numbers from the very
start. Heisenberg's arrays of transition amplitudes \cite{heisenberg1925}
were recognised by Born and Jordan \cite{bornjordan1925} as matrices obeying
$pq-qp=(h/2\pi i)\,I$, with the imaginary unit built in; $i$ stands next to
the time derivative in Schr\"odinger's wave
equation \cite{schrodinger1926}; and Born's statistical interpretation
\cite{born1926} extracts real probabilities from complex amplitudes. Why the
amplitudes \emph{have} to be complex, however, has never been fully settled.

Several answers have been proposed. Birkhoff and von Neumann
\cite{birkhoffvn1936} noticed that the quantum logic can be realised over the
real, the complex or the quaternionic numbers, and Sol\`er's theorem
\cite{soler1995} later showed that, under natural assumptions, these three are
the only possibilities. Stueckelberg \cite{stueckelberg1960} formulated
quantum theory in a real Hilbert space and found that an uncertainty principle
requires an operator $J$ with $J^2=-I$ commuting with the observables.
Hestenes relates the imaginary unit to the Clifford algebra of spacetime
\cite{hestenes}. More recently, Moretti and Oppio \cite{morettioppio2017}
showed that for an elementary relativistic system in a real Hilbert space,
Poincar\'e symmetry produces such a $J$, unique up to sign; in a companion
paper \cite{moretti} they reduce the quaternionic case to the complex one.

These results describe conditions under which a complex structure $J$ arises
in a real Hilbert space. The conditions are specific: in
\cite{morettioppio2017} the system is assumed to be elementary and to carry a
representation of the full Poincar\'e group. This is a natural idealisation for
an isolated system in Minkowski spacetime, but it does not cover, for example,
a system in a prescribed external field, or a curved spacetime that does not
admit the Poincar\'e group as a group of isometries. Moreover, the formalism of quantum probability is also used far from atomic
physics, for instance in models of cognition and decision making
\cite{khrennikov}; more recently, it has been argued that quantum logics
themselves can serve as a framework for modelling human cognition
\cite{cuesta2025}. Also the logic of quantum algorithms may need only the
real structure. In these contexts there is no
Poincar\'e symmetry that could single out a complex structure. When no such $J$ is given
in advance, the observables are self-adjoint operators on a real Hilbert space,
and the first tool that is needed is their spectral theory over $\R$. The need
for such an account arose, in particular, in work on the infinite-dimensional
geometry of Krein spaces \cite{jadczyk}.

\subsection{Real and complex Hilbert spaces}\label{subsecrealcomplex}

Since real and complex Hilbert spaces are treated here side by side, we first
state precisely how they are related. Let $\h$ be a complex Hilbert space with
scalar product $(x,y)$, antilinear in $x$ and linear in $y$. Restricting the
scalars to $\R$ and taking $(x,y)_\R:=\mathrm{Re}\,(x,y)$ we obtain a real
Hilbert space $\h_\R$ with the same vectors and the same norm. This passage
loses information: multiplication by $i$ is no longer part of the structure of
$\h_\R$. It has to be remembered separately, as the operator $Jx:=ix$, which is
orthogonal and satisfies $J^2=-I$. Conversely, a real Hilbert space together
with an orthogonal operator $J$ such that $J^2=-I$ is a complex Hilbert space,
with $(\alpha+i\beta)x:=\alpha x+\beta Jx$ and
$(x,y):=(x,y)_\R-i\,(x,Jy)_\R$. A real Hilbert space need not admit such a $J$
(it does not if its dimension is finite and odd), and if it does, $J$ is not
unique. Thus the two notions are not equivalent: a complex Hilbert space is a
real Hilbert space \emph{equipped with an additional structure} $J$. Even when a distinguished $J$ is available, requiring all observables to
commute with it is a genuine restriction. An orthogonal projection on the real
Hilbert space commutes with $J$ if and only if its range is invariant under
$J$; in particular, the projection onto a line $\R x$, $x\neq0$, never does,
since $Jx$ is orthogonal to $x$. Thus, passing to the complex theory replaces
the lattice of all closed subspaces by the proper sublattice of $J$-invariant
ones, and none of the atoms of the former belongs to the latter. Whether this
restriction is appropriate depends on the application, for instance on which
lattice of propositions one wishes to represent; a spectral theory over $\R$
does not impose it in advance.

The real framework is also more general than the complex one in the following
sense: a theorem about operators on an arbitrary real Hilbert space can be
applied to $\h_\R$, for every complex $\h$. For spectral theory this
is useful, because the additional structure is not lost on the way. If $A$ is a bounded
self-adjoint operator on $\h$, then $A$ is self-adjoint on $\h_\R$ and commutes
with $J$. The spectral projections and the functions of $A$ constructed below
commute with every bounded operator commuting with $A$, hence in particular
with $J$; they are therefore complex linear, and they coincide with those
constructed in $\h$. In the other direction no such direct passage exists: to
apply a theorem on complex Hilbert spaces to a real Hilbert space, one has to
enlarge the space.

\subsection{Why a direct real approach}\label{subsecwhy}

The usual way to enlarge the space is complexification: a real Hilbert space
$\h$ is embedded into $\h_\C=\h\oplus i\h$, the complex theorem is applied
there, and the result is brought back to $\h$. This is a correct and efficient
method. The direct approach has the following advantages.

\emph{(a) It shows which hypotheses are used.} Over $\C$ an operator with
$(x,Ax)\geq0$ for all $x$ is automatically self-adjoint; over $\R$ it need not
be, since the quadratic form determines only the symmetric part of $A$
(Remark~\ref{rempolreal}). A proof valid over both fields has to say at each
step whether it uses the symmetry of $A$ or only its quadratic form.

\emph{(b) It needs no descent argument.} After complexification, the spectral
projections and the functions of $A$ are operators on $\h_\C$, and one has to
prove that they commute with the canonical conjugation $x+iy\mapsto x-iy$
before they can be restricted to $\h$. In the direct approach all operators act
on $\h$ from the beginning, and the spectral family is defined by the order
structure alone, through the kernels of positive parts.

\emph{(c) It exhibits complex structures instead of presupposing them.} Over
$\C$, multiplication by $i$ turns skew-adjoint operators into self-adjoint
ones, so the two classes have the same spectral theory. Over $\R$ they are
different, and a skew-adjoint operator produces an operator $J$ of the kind
discussed above. The simplest example is the following.

\begin{example}\label{exintro}
Let $\omega>0$ and let $T(x_1,x_2)=(-\omega x_2,\omega x_1)$ on $\h=\R^2$. Then
$T^*=-T$ and $T^*T=\omega^2I$. Hence $\vert T\vert=\sqrt{T^*T}=\omega I$, and the
polar decomposition $T=J\vert T\vert$ gives $J(x_1,x_2)=(-x_2,x_1)$, the
rotation by $\pi/2$, with $J^2=-I$. The complex structure is obtained in one
step, inside $\h$. If we complexify instead, $T_\C$ has the eigenvalues
$\pm i\omega$ with eigenvectors $(1,\mp i)$. These do not lie in $\R^2$, and
neither of the two spectral projections $P_\pm$ maps $\R^2$ into itself; only
the combination $iP_+-iP_-$ does, and it is again $J$. The direct argument works
without change in infinite dimensions, where eigenvectors need not exist: by
Corollary~\ref{corantiherm}, the polar decomposition of any bounded skew-adjoint
operator $T$ on a real Hilbert space yields an operator $J$ with $J^2=-I$ on
$\mathrm{Ker}(T)^\perp$.
\end{example}

Differences between $\R$ and $\C$ are familiar from other parts of mathematics as
well: real Clifford algebras have period $8$ rather than $2$, and so does real
$K$-theory, which in addition has torsion \cite{abs1964,atiyahreality}. In this
precise sense a real theory can carry distinctions that disappear after
complexification; for spectral theory the relevant distinctions are the ones
listed in (a)--(c).

\subsection{Relation to the literature and contribution of this review}\label{subsecliterature}

There is no shortage of excellent accounts of spectral theory in complex
Hilbert spaces, from Reed and Simon \cite{reed} and Simon's comprehensive
\emph{Operator Theory} \cite{Simon} to the textbook of Hunter and Nachtergaele
\cite{hunter} and Nonnenmacher's lecture notes \cite{Nonnenmacher}, where the
continuous functional calculus is obtained from the Helffer--Sj\"ostrand
formula. Many of them build the continuous functional calculus with tools
that are genuinely complex, such as the Gelfand isomorphism (see
\cite[Appendix~I]{dixmier} for a concise summary), and obtain the square root
and the spectral measure from it.

For real Hilbert spaces the spectral theorem is often, though not always,
derived from the complex one. Complexification is used by Goodrich
\cite{goodrich} and Vasilescu \cite{vasilescu} for bounded normal operators, and
in the monograph of Li \cite{li} on real operator algebras. Haase
\cite[Thm~7.3]{haase} states the Borel functional calculus for commuting
self-adjoint operators on a real Hilbert space explicitly; the main proof given
there uses complexification, but it is also indicated how this can be avoided.

In the works just cited we have not found a detailed exposition which treats real and
complex Hilbert spaces simultaneously, with the same proofs, from the square
root to the spectral family and the functional calculus; which uses
neither complexification nor Gelfand theory; and which records what happens
with antilinear operators in the complex case. The aim of this review is to
provide one. We follow the older, elementary approach of Lusternik and Sobolev
\cite{lus}, which is also used by Kreyszig \cite{krey} and Pedersen \cite{pet};
M\"uger \cite{mug} follows the same idea with a different expansion. The square
root of a positive operator comes first, from the binomial series; the polar
decomposition and the positive and negative parts of a self-adjoint operator
follow; and the spectral family is defined directly from the kernels of the
positive parts $A_\lambda^+$ of $A_\lambda=A-\lambda I$. The reasoning is
sometimes longer than the Gelfand-theoretic one, but it uses only order
properties of self-adjoint operators.

The main theorems presented here are established results, and no novelty is
claimed for them. The contribution of the review is the following.
\begin{enumerate}
\item[(1)] The main contribution is a \emph{unified development} of the
 spectral theory of bounded self-adjoint operators over $\R$ and $\C$, with
 detailed proofs from the square root to the Borel functional calculus. The points at which the
 two cases differ are stated explicitly.
\item[(2)] The means by which this is achieved is the \emph{direct construction
 of the spectral family} from positive parts, a known method, which is checked
 here to work over both fields.
\item[(3)] The spectral measure and the \emph{Borel functional calculus} are
 derived from the spectral family over both fields, without complexification.
 Only standard facts about finite measures on $\R$ are taken from outside. The
 functoriality $g(f(A))=(g\circ f)(A)$ and its consequence for spectral measures
 are proved as well.
\item[(4)] Some supplementary facts are formulated and proved because we have
 not found them stated in this form in the works cited, although they will not surprise
 experts: the behaviour of all constructions with respect to antilinear
 operators (Theorem~\ref{thmanti}), including the polar decomposition of
 antilinear maps, and the realisation of the completion of a real pre-Hilbert
 space as its dual (Appendix~\ref{appA}).
\end{enumerate}

\subsection{Commutation with antilinear operators}\label{subsecantiintro}

Let $\h$ be a complex Hilbert space. A map $C\colon\h\to\h$ is
\emph{antilinear} if $C(x+y)=Cx+Cy$ and $C(ax)=\bar a\,Cx$ for $a\in\C$, and it
is \emph{bounded} if $\Vert C\Vert=\sup_{\Vert x\Vert\leq1}\Vert Cx\Vert<\infty$.
It \emph{commutes} with $A\in L(\h)$ if $CA=AC$ as maps, that is, $C(Ax)=A(Cx)$
for all $x\in\h$. Then $C$ commutes with $aA$ for real $a$, whereas for complex $a$ one has
$C(aA)=\bar a\,AC$. For this reason real-valued and complex-valued functions of
$A$ behave differently. If $g=u+iv$ is a bounded Borel function on $\R$ with $u,v$
real-valued, we put $g(A):=u(A)+i\,v(A)$, so that $\bar g(A)=u(A)-i\,v(A)=g(A)^*$.

\begin{theorem}[Commutation with antilinear operators]\label{thmanti}
Let $A$ be a bounded self-adjoint operator on a complex Hilbert space $\h$, and
let $C$ be a bounded antilinear operator on $\h$ such that $CA=AC$. Neither
invertibility of $C$ nor any relation between $C$ and $C^*$ is assumed.
\begin{enumerate}
\item[{\rm (i)}] $C$ commutes with $\vert A\vert$, with $A^+$ and $A^-$, with all
 spectral projections $E_\lambda$ and $E_A(\Delta)$, where $\lambda\in\R$ and
 $\Delta\subseteq\R$ is a Borel set, with $g(A)$ for every \emph{real-valued}
 bounded Borel function $g$, and, if $A\geq0$, with $\sqrt A$.
\item[{\rm (ii)}] If $g$ is a \emph{complex-valued} bounded Borel function, then
 \be C\,g(A)=\bar g(A)\,C=g(A)^*C.\label{eqanti}\ee
\item[{\rm (iii)}] For $g=u+iv$ as in {\rm (ii)}, $C$ commutes with $g(A)$ if and
 only if $v(A)C=0$. If the range of $C$ is dense, in particular if $C$ is a
 conjugation or an antiunitary operator, this holds if and only if $v(A)=0$, that is, if
 and only if $g$ is real-valued outside a Borel set $N$ with $E_A(N)=0$.
\end{enumerate}
\end{theorem}

The proof is given in Subsection~\ref{subsecborelcalc}; the individual parts of
(i) are proved where the respective operators are constructed. The simplest
example in which $C$ does not commute with $g(A)$ is $\h=\C$, $A=I$,
$Cx=\bar x$ and $g=i$. A familiar instance of \eqref{eqanti} is an antiunitary
time reversal operator $C$ commuting with a Hamiltonian $A$: with
$g(\lambda)=e^{-it\lambda}$ it reads $C\,e^{-itA}=e^{itA}\,C$.

Part (i) also shows what is gained by working over $\R$. Every bounded
$\R$-linear operator $T$ on $\h$ is the sum of a linear and an antilinear one,
\be T=\tfrac12\,(T-JTJ)+\tfrac12\,(T+JTJ),\qquad Jx=ix,\label{eqlinanti}\ee
and if $T$ commutes with $A$, so do both summands, since $J$ commutes with $A$.
Hence the commutation property for linear \emph{and} antilinear operators on
$\h$ is the same as the commutation property for \emph{all} bounded operators on
the real Hilbert space $\h_\R$: the antilinear statement is precisely what
the real theory adds to the complex one.

\subsection{Plan of the paper}\label{subsecplan}

Section~\ref{secprelim} collects the Hilbert space
preliminaries, with the differences between the real and the complex case
made explicit (Remark~\ref{rempolreal}). Section~\ref{secsqrt} proves the
square root lemma (Theorem~\ref{thm:sqrt}), Section~\ref{secpolar} treats
partial isometries and the polar decomposition, and Section~\ref{secabs} the
absolute value and the positive part. Section~\ref{secresid} constructs the
resolution of the identity (Theorem~\ref{thmresid}), Section~\ref{secfc}
develops the polynomial and continuous functional calculus, and
Section~\ref{secresidspec} relates the spectrum and the eigenvalues of $A$ to
the growth and the jumps of $E_\lambda$. Section~\ref{secspint} proves the spectral integral representation of
$f(A)$ and constructs the spectral measure, and Section~\ref{secborel} treats the
Borel functional calculus. Appendix~\ref{appA} shows that
the completion of a real pre-Hilbert space can be realised as its dual
(Theorem~\ref{thmdualcompl}), and Appendix~\ref{appB} proves the Cauchy
product theorem used in the binomial series argument
(Theorem~\ref{thmcauchy}).

Throughout, $\mathbb{F}$ denotes $\R$ or $\C$, scalar products are antilinear
in the first argument and linear in the second, and $L(\h)$ is the algebra of
bounded linear operators on $\h$.

\section{Hilbert space preliminaries}\label{secprelim}

\subsection{Sesquilinear forms and the polarization identity}\label{subsecsesq}
Throughout, $\mathbb{F}$ denotes either $\R$ or $\C$, and $V$ is a vector
space over $\mathbb{F}$. If $a\in\mathbb{C}$, then $\bar{a}$ stands for the complex conjugate of $a$. If $a\in\mathbb{R}$, then $\bar{a}=a$. 
\begin{definition}\label{defsesq}
A map $f\colon V\times V\to\mathbb{F}$ is called a \emph{sesquilinear form} if,
for all $x,x',y,y'\in V$ and $a\in\mathbb{F}$,
\begin{align*}
 f(x+x',y)&=f(x,y)+f(x',y), & f(ax,y)&=\bar a\, f(x,y),\\
 f(x,y+y')&=f(x,y)+f(x,y'), & f(x,ay)&=a\, f(x,y).
\end{align*}
The function $q_f(x):=f(x,x)$ is called the \emph{quadratic form}
associated with $f$. The form $f$ is called \emph{Hermitian} if
\be \overline{f(x,y)}=f(y,x)\qquad (x,y\in V).\label{eqhermf}\ee
\end{definition}

\begin{remark}\label{remconv}
Thus, in the complex case, a sesquilinear form is antilinear in the
\emph{first} argument and linear in the \emph{second}. This convention is used
throughout the paper; in particular the scalar product $(x,y)$ of a complex
pre-Hilbert space is antilinear in $x$ and linear in $y$. In the real case
complex conjugation is the identity, so ``sesquilinear'' means ``bilinear''
and ``Hermitian'' means ``symmetric''.
\end{remark}

\begin{lemma}[Polarization identity]\label{lempol}
Let $f$ be a sesquilinear form on $V$ and $q=q_f$. Then for all $x,y\in V$:
\begin{enumerate}
\item[(i)] if $\mathbb{F}=\R$,
\be q(x+y)-q(x-y)=2\big(f(x,y)+f(y,x)\big);\label{eqpolrgen}\ee
in particular, if $f$ is symmetric,
\be 4f(x,y)=q(x+y)-q(x-y);\label{eqpolr}\ee
\item[(ii)] if $\mathbb{F}=\C$,
\be 4f(x,y)=q(x+y)-q(x-y)-i\,q(x+iy)+i\,q(x-iy),\label{eqpolc}\ee
or, more compactly, $4f(x,y)=\sum_{k=0}^{3} i^{-k}\,q(x+i^k y)$.
\end{enumerate}
\end{lemma}

\begin{proof}
For any scalar $c\in\mathbb{F}$ with $|c|=1$, sesquilinearity gives
\be q(x+cy)=q(x)+c\,f(x,y)+\bar c\,f(y,x)+q(y),\label{eqqexp}\ee
where we used $\bar c c=|c|^2=1$ in the last term.

(i) Taking $c=1$ and $c=-1$ in \eqref{eqqexp} and subtracting, we obtain
\eqref{eqpolrgen}. If $f$ is symmetric, then $f(y,x)=f(x,y)$, and
\eqref{eqpolrgen} becomes \eqref{eqpolr}.

(ii) Take $c=i^k$, $k=0,1,2,3$, in \eqref{eqqexp}, multiply by
$i^{-k}=\overline{i^k}$, and sum over $k$:
\[
 \sum_{k=0}^{3} i^{-k}q(x+i^ky)
 =\big(q(x)+q(y)\big)\sum_{k=0}^{3} i^{-k}
 +4f(x,y)
 +f(y,x)\sum_{k=0}^{3}(-1)^{k}.
\]
Both sums vanish, which gives $4f(x,y)=\sum_{k=0}^3 i^{-k}q(x+i^ky)$.
Writing out the four terms ($i^{-1}=-i$, $i^{-2}=-1$, $i^{-3}=i$) gives
\eqref{eqpolc}.
\end{proof}

\begin{remark}\label{rempolreal}
In the complex case \eqref{eqpolc} holds for \emph{every} sesquilinear form,
so a complex sesquilinear form is uniquely determined by its quadratic form.
In the real case this is false without symmetry: the quadratic form only
determines the symmetric part $\tfrac12\big(f(x,y)+f(y,x)\big)$ of $f$. For
example, on $V=\R^2$ the form $f(x,y)=x_1y_2-x_2y_1$ is nonzero, while
$f(x,x)=0$ for all $x$. For operators this means: if $R$ is the rotation by
$\pi/2$ in the Euclidean plane, then $(x,Rx)=0$ for all $x$, although
$R\neq0$ and $R$ is not symmetric. This is the reason why, in the real case,
self-adjointness has to be part of the definition of a positive operator
(Subsection~\ref{secpos}).
\end{remark}

If $f$ is Hermitian, then $\overline{f(x,x)}=f(x,x)$, so the quadratic form
$q_f$ is real-valued. In the complex case the converse also holds.

\begin{proposition}\label{prophermf}
Let $\mathbb{F}=\C$ and let $f$ be a sesquilinear form on $V$ such that
$f(x,x)\in\R$ for all $x\in V$. Then $f$ is Hermitian.
\end{proposition}

\begin{proof}
Define $g(x,y):=\overline{f(y,x)}$. Then $g$ is again sesquilinear: for
$a\in\C$,
$g(ax,y)=\overline{f(y,ax)}=\overline{a f(y,x)}=\bar a\, g(x,y)$ and
$g(x,ay)=\overline{f(ay,x)}=\overline{\bar a f(y,x)}=a\, g(x,y)$, while
additivity in each argument is clear. Moreover
$g(x,x)=\overline{f(x,x)}=f(x,x)$ for all $x$, because $f(x,x)$ is real.
Applying \eqref{eqpolc} to $g$ and to $f$, whose quadratic forms coincide,
we get $g=f$, that is $\overline{f(y,x)}=f(x,y)$ for all $x,y$.
\end{proof}
\subsection{Pre-Hilbert space}\label{subsecprehilb}

We first work in a general pre-Hilbert space, and only later restrict to
Hilbert spaces, where stronger results are available.

\begin{definition}\label{defprehilb}
A \emph{pre-Hilbert space} (over $\mathbb{F}=\R$ or $\C$) is a vector space
$\h$ over $\mathbb{F}$ together with a Hermitian sesquilinear form
$(\cdot,\cdot)$ on $\h$, called the \emph{scalar product}, such that
$(x,x)\geq 0$ for all $x\in\h$, and $(x,x)=0$ only if $x=0$. We write
$\Vert x\Vert=(x,x)^{1/2}$.
\end{definition}

\begin{remark}\label{remprehilbsym}
In the complex case the Hermitian property need not be assumed separately:
since $(x,x)$ is real for all $x$, it follows from
Proposition~\ref{prophermf}. In the real case symmetry is a genuine extra
assumption (cf.\ Remark~\ref{rempolreal}): the bilinear form
$(x,y)=x_1y_1+x_2y_2+x_1y_2-x_2y_1$ on $\R^2$ satisfies $(x,x)=x_1^2+x_2^2>0$
for $x\neq0$, but is not symmetric.
\end{remark}

\begin{lemma}[Cauchy--Bunyakovsky--Schwarz inequality]\label{lemcbs}
For all $x,y\in\h$ we have $\vert(x,y)\vert\leq\Vert x\Vert\,\Vert y\Vert$.
Consequently $\Vert\cdot\Vert$ is a norm on $\h$.
\end{lemma}

\begin{proof}
If $(x,y)=0$ there is nothing to prove. Otherwise, replacing $x$ by $cx$ with
$c=(x,y)/\vert(x,y)\vert$ (which changes neither $\vert(x,y)\vert$
nor $\Vert x\Vert$), we may assume $(x,y)>0$; then also $(y,x)=\overline{(x,y)}=(x,y)$.
For every real $t$,
\[
 0\leq (x+ty,x+ty)=\Vert x\Vert^2+2t\,(x,y)+t^2\Vert y\Vert^2 .
\]
A real quadratic polynomial in $t$ that is nonnegative everywhere has a
nonpositive discriminant (if $y=0$ the claim is trivial), so
$(x,y)^2\leq\Vert x\Vert^2\Vert y\Vert^2$. The triangle inequality follows from
$\Vert x+y\Vert^2=\Vert x\Vert^2+2\,\mathrm{Re}\,(x,y)+\Vert y\Vert^2
\leq(\Vert x\Vert+\Vert y\Vert)^2$; the other norm axioms are immediate.
\end{proof}

A linear operator $A$ on $\h$ is \emph{bounded} if
$\Vert A\Vert:=\sup_{\Vert x\Vert\leq1}\Vert Ax\Vert<\infty$. We denote by
$L(\h)$ the algebra of all bounded linear operators on $\h$.

\begin{definition}\label{defsa}
An operator $A\in L(\h)$ is called \emph{self-adjoint} if
\be (x,Ay)=(Ax,y)\qquad (x,y\in\h).\label{eqsa}\ee
\end{definition}

\begin{remark}
In a pre-Hilbert space a bounded operator need not have an adjoint, since the
Riesz representation theorem may fail (see the next subsection). Condition
\eqref{eqsa} is therefore formulated directly, without reference to $A^*$.
For an operator $A$ we write $f_A(x,y):=(x,Ay)$; this is a sesquilinear form,
and \eqref{eqsa} says exactly that $f_A$ is Hermitian, because
$\overline{f_A(x,y)}=\overline{(x,Ay)}=(Ay,x)$ and $f_A(y,x)=(y,Ax)$.
\end{remark}

\subsection{Linear functionals and the Riesz representation theorem}\label{subsecriesz}

In this subsection we recall the Riesz representation theorem, show that it
characterizes Hilbert spaces among pre-Hilbert spaces, and use it to construct
the adjoint of a bounded operator. Throughout, $\h$ is a real or complex
pre-Hilbert space, $\h\neq\{0\}$.

The norm of a linear functional $f$ on $\h$ is
\begin{equation}
 \Vert f\Vert=\sup_{\Vert x\Vert\leq 1}\vert f(x)\vert\in[0,\infty].
\end{equation}
The functional $f$ is called \emph{bounded} if $\Vert f\Vert<\infty$;
equivalently, $f$ is continuous, and then
$\vert f(x)\vert\leq\Vert f\Vert\,\Vert x\Vert$ for all $x$.

\begin{exe}
Show that
\begin{equation}
 \Vert f\Vert=\sup_{\Vert x\Vert=1}\vert f(x)\vert
 =\sup_{x\neq 0}\frac{\vert f(x)\vert}{\Vert x\Vert}.
\end{equation}
(Hint: write $x=\Vert x\Vert u$ with $\Vert u\Vert=1$ and use homogeneity.)
\end{exe}

The space of all bounded linear functionals on $\h$ is denoted $\h^*$ and is
called the \emph{dual} of $\h$. With the norm above, $\h^*$ is a Banach space
(this holds for the dual of every normed space).

Every vector $z\in\h$ defines a functional $f_z\in\h^*$ by
\be f_z(x)=(z,x)\qquad(x\in\h).\label{eqfz}\ee
It is linear because the scalar product is linear in its second argument,
and bounded by the Cauchy--Bunyakovsky--Schwarz inequality
(Lemma~\ref{lemcbs}). The question is whether every $f\in\h^*$ is of this
form.

\begin{lemma}\label{lemrieszpre}
Let $\h$ be a pre-Hilbert space.
\begin{enumerate}
\item[(i)] For every $z\in\h$ we have $\Vert f_z\Vert=\Vert z\Vert$.
\item[(ii)] If $f_z=f_{z'}$, then $z=z'$.
\item[(iii)] For $z,z'\in\h$ and $a\in\mathbb{F}$ we have
 $f_{z+z'}=f_z+f_{z'}$ and $f_{az}=\bar a\, f_z$.
\end{enumerate}
\end{lemma}

\begin{proof}
(i) By Lemma~\ref{lemcbs}, $\vert f_z(x)\vert\leq\Vert z\Vert\,\Vert x\Vert$,
so $\Vert f_z\Vert\leq\Vert z\Vert$. If $z\neq0$, then
$f_z(z)=\Vert z\Vert^2$, so $\Vert f_z\Vert\geq\Vert z\Vert$.
(ii) If $(z-z',x)=0$ for all $x$, take $x=z-z'$ to get $z=z'$.
(iii) This is the antilinearity of the scalar product in its first
argument: $f_{az}(x)=(az,x)=\bar a\,(z,x)=\bar a\, f_z(x)$.
\end{proof}

Thus $z\mapsto f_z$ is an injective antilinear (linear, in the real case)
isometry of $\h$ into $\h^*$. The Riesz theorem says that in a Hilbert space
it is also surjective.

\begin{theorem}[Riesz representation theorem]\label{thmriesz}
Let $\h$ be a Hilbert space. For every $f\in\h^*$ there exists a unique vector
$x_f\in\h$ such that
\begin{equation}
 f(x)=(x_f,x)\qquad(x\in\h).
 \label{eqriesz}
\end{equation}
The map $f\mapsto x_f$ is an antilinear (linear, in the real case) isometric
bijection of $\h^*$ onto $\h$; in particular $\Vert x_f\Vert=\Vert f\Vert$ and
$x_{af+bg}=\bar a\,x_f+\bar b\,x_g$.
\end{theorem}

\begin{proof}
Existence is the content of the theorem; a proof can be found in almost every
textbook on functional analysis, although not all of them treat the real and
complex cases together. A proof valid in both cases is given in
\cite[Ch.~V.6.1, p.~136]{bourbaki}. Uniqueness, the isometry property and
antilinearity follow from Lemma~\ref{lemrieszpre}: the map $f\mapsto x_f$ is
the inverse of $z\mapsto f_z$.
\end{proof}

In a pre-Hilbert space that is not complete, existence may fail.

\begin{example}\label{exriesz}
Let $\h$ be the space of finitely supported sequences $x=(x_n)_{n\geq1}$ with
$(x,y)=\sum_n\bar x_n y_n$, and let $f(x)=\sum_n x_n/n$. By the
Cauchy--Bunyakovsky--Schwarz inequality in $\ell^2$,
$\vert f(x)\vert\leq\big(\sum_n n^{-2}\big)^{1/2}\Vert x\Vert$, so $f\in\h^*$.
If we had $f=f_z$ with $z\in\h$, then $\bar z_n=(z,e_n)=f(e_n)=1/n$ for every
$n$, where $e_n$ is the $n$-th unit vector, so $z$ would not be finitely
supported.
\end{example}

In fact the Riesz theorem characterizes Hilbert spaces, in the same way in the
real and in the complex case.

\begin{proposition}\label{proprieszchar}
A pre-Hilbert space $\h$ is a Hilbert space if and only if every $f\in\h^*$ is
of the form $f=f_z$ for some $z\in\h$.
\end{proposition}

\begin{proof}
``Only if'' is Theorem~\ref{thmriesz}. Conversely, assume that $z\mapsto f_z$
is surjective, and let $(x_n)$ be a Cauchy sequence in $\h$. By
Lemma~\ref{lemrieszpre}, $\Vert f_{x_n}-f_{x_m}\Vert=\Vert f_{x_n-x_m}\Vert
=\Vert x_n-x_m\Vert$, so $(f_{x_n})$ is a Cauchy sequence in the Banach space
$\h^*$ and converges to some $f\in\h^*$. By assumption $f=f_z$ for some
$z\in\h$, and then $\Vert x_n-z\Vert=\Vert f_{x_n}-f_z\Vert\to0$. Hence $\h$
is complete.
\end{proof}

\medskip
\noindent\emph{The adjoint.}
Let $\h,\h'$ be Hilbert spaces over the same field, and denote by
$L(\h,\h')$ the space of bounded linear maps from $\h$ to $\h'$; in the
complex case, denote by $L^a(\h,\h')$ the space of bounded antilinear maps
($T(ax)=\bar a\,Tx$).

\begin{proposition}\label{propadj}
\begin{enumerate}
\item[(i)] For $T\in L(\h,\h')$ there is a unique map $T^*\colon\h'\to\h$ such
that
\be (T^*y,x)=(y,Tx)\qquad(x\in\h,\ y\in\h').\label{eqadjlin}\ee
$T^*$ is linear, bounded, and $\Vert T^*\Vert\leq\Vert T\Vert$.
\item[(ii)] For $T\in L^a(\h,\h')$ there is a unique map $T^*\colon\h'\to\h$
such that
\be (x,T^*y)=(y,Tx)\qquad(x\in\h,\ y\in\h').\label{eqadjanti}\ee
$T^*$ is antilinear, bounded, and $\Vert T^*\Vert\leq\Vert T\Vert$.
\end{enumerate}
\end{proposition}

\begin{proof}
(i) Fix $y\in\h'$. The functional $x\mapsto(y,Tx)$ is linear, since $T$ is
linear and the scalar product is linear in its second argument, and
$\vert(y,Tx)\vert\leq\Vert y\Vert\,\Vert T\Vert\,\Vert x\Vert$. By
Theorem~\ref{thmriesz} there is a unique vector, which we call $T^*y$, with
$(T^*y,x)=(y,Tx)$ for all $x$, and
$\Vert T^*y\Vert\leq\Vert T\Vert\,\Vert y\Vert$. For $a\in\mathbb{F}$,
\[
 (T^*(ay),x)=(ay,Tx)=\bar a\,(y,Tx)=\bar a\,(T^*y,x)=(a\,T^*y,x)
\]
for all $x$, hence $T^*(ay)=a\,T^*y$ by uniqueness; additivity is proved in
the same way.

(ii) Fix $y\in\h'$. Now $x\mapsto(y,Tx)$ is antilinear, because
$(y,T(ax))=(y,\bar a\,Tx)=\bar a\,(y,Tx)$; hence its complex conjugate
$x\mapsto\overline{(y,Tx)}=(Tx,y)$ is linear, and it is bounded by
$\Vert T\Vert\,\Vert y\Vert$. By Theorem~\ref{thmriesz} there is a unique
vector $T^*y$ with $(T^*y,x)=(Tx,y)$ for all $x$; taking complex conjugates,
this is \eqref{eqadjanti}. For $a\in\C$,
\[
 (T^*(ay),x)=(Tx,ay)=a\,(Tx,y)=a\,(T^*y,x)=(\bar a\,T^*y,x),
\]
hence $T^*(ay)=\bar a\,T^*y$; additivity and the norm bound follow as in (i).
\end{proof}

\begin{remark}\label{remadj}
Taking complex conjugates in \eqref{eqadjlin} gives the equivalent form
$(x,T^*y)=(Tx,y)$ for linear $T$. A bounded linear operator $A$ on a Hilbert
space $\h$ is self-adjoint in the sense of Definition~\ref{defsa} if and only
if $A^*=A$. Applying (i) or (ii) to $T^*$ shows that $T^{**}=T$, and hence
$\Vert T^*\Vert=\Vert T\Vert$.
\end{remark}
\subsection{Bounded sesquilinear forms and operators}\label{subsecforms}

We now show that the norm of a bounded operator coincides with the norm of
the associated sesquilinear form. This will be the main tool in the next
subsection. Throughout, $\h$ is a real or complex pre-Hilbert space; recall
(Remark~\ref{remconv}) that in the real case ``sesquilinear'' means
``bilinear''.

The norm of a sesquilinear form $f$ on $\h$ is
\begin{equation}
 \Vert f\Vert=\sup_{\Vert x\Vert\leq1,\,\Vert y\Vert\leq1}\vert f(x,y)\vert
 \in[0,\infty],
 \label{eqnormf}
\end{equation}
and $f$ is called \emph{bounded} if $\Vert f\Vert<\infty$. In that case
\be \vert f(x,y)\vert\leq\Vert f\Vert\,\Vert x\Vert\,\Vert y\Vert
 \qquad(x,y\in\h).\label{eqfbound}\ee

\begin{exe}
Show that, for $\h\neq\{0\}$,
\begin{equation}
 \Vert f\Vert=\sup_{\Vert x\Vert=\Vert y\Vert=1}\vert f(x,y)\vert
 =\sup_{x,y\neq0}\frac{\vert f(x,y)\vert}{\Vert x\Vert\,\Vert y\Vert},
\end{equation}
and deduce \eqref{eqfbound}.
(Hint: scale $x$ and $y$ to unit vectors, as in the exercise of
Subsection~\ref{subsecriesz}.)
\end{exe}

For a linear operator $A$ on $\h$ we use the sesquilinear form
\be f_A(x,y)=(x,Ay)\qquad(x,y\in\h)\label{eqfa}\ee
introduced in Subsection~\ref{subsecprehilb}.

\begin{proposition}\label{propfa}
Let $A$ be a linear operator on a real or complex pre-Hilbert space $\h$.
Then $f_A$ is bounded if and only if $A$ is bounded, and
\begin{equation}
 \Vert f_A\Vert=\Vert A\Vert.
 \label{eqfaa}
\end{equation}
\end{proposition}

\begin{proof}
By the Cauchy--Bunyakovsky--Schwarz inequality (Lemma~\ref{lemcbs}),
\be \vert f_A(x,y)\vert=\vert(x,Ay)\vert\leq\Vert x\Vert\,\Vert Ay\Vert
 \leq\Vert A\Vert\,\Vert x\Vert\,\Vert y\Vert,\label{eqnfa}\ee
hence $\Vert f_A\Vert\leq\Vert A\Vert$.

Conversely, assume $\Vert f_A\Vert<\infty$ (otherwise there is nothing to
prove) and let $y\in\h$. Taking $x=Ay$ in \eqref{eqfbound} we get
\[
 \Vert Ay\Vert^2=f_A(Ay,y)\leq\Vert f_A\Vert\,\Vert Ay\Vert\,\Vert y\Vert .
\]
If $Ay\neq0$, dividing by $\Vert Ay\Vert$ gives
$\Vert Ay\Vert\leq\Vert f_A\Vert\,\Vert y\Vert$; if $Ay=0$ this inequality is
trivial. Hence $A$ is bounded and $\Vert A\Vert\leq\Vert f_A\Vert$.
\end{proof}

In a Hilbert space every bounded sesquilinear form arises in this way.

\begin{proposition}\label{propformop}
Let $\h$ be a Hilbert space and $f$ a bounded sesquilinear form on $\h$. Then
there is a unique $A\in L(\h)$ such that $f=f_A$, and $\Vert A\Vert=\Vert f\Vert$.
Thus $A\mapsto f_A$ is an isometric linear bijection of $L(\h)$ onto the space
of bounded sesquilinear forms on $\h$, and $A$ is self-adjoint if and only if
$f_A$ is Hermitian.
\end{proposition}

\begin{proof}
Fix $y\in\h$. Since $f$ is antilinear in its first argument, the functional
$x\mapsto\overline{f(x,y)}$ is linear, and by \eqref{eqfbound} it is bounded
with norm at most $\Vert f\Vert\,\Vert y\Vert$. By the Riesz theorem
(Theorem~\ref{thmriesz}) there is a unique vector, which we call $Ay$, such
that $\overline{f(x,y)}=(Ay,x)$, i.e.
\[
 f(x,y)=(x,Ay)\qquad(x\in\h).
\]
For $a\in\mathbb{F}$ and $y,y'\in\h$ we have
$(x,A(ay+y'))=f(x,ay+y')=a\,f(x,y)+f(x,y')=(x,aAy+Ay')$ for all $x$, so $A$
is linear; it is bounded with $\Vert A\Vert=\Vert f\Vert$ by
Proposition~\ref{propfa}. Uniqueness follows because $(x,Ay)=(x,A'y)$ for all
$x$ implies $Ay=A'y$. The last statement was noted in
Subsection~\ref{subsecprehilb}.
\end{proof}

\subsection{Positive operators}\label{secpos}

\begin{definition}\label{deforder}
Let $A,B\in L(\h)$ be self-adjoint. We write $A\leq B$ (or $B\geq A$) if
\be (x,Ax)\leq (x,Bx)\qquad (x\in\h).\ee
We call $A$ \emph{positive} if $A\geq 0$.
\end{definition}

(Both sides are real: $(x,Ax)=\overline{(Ax,x)}=\overline{(x,Ax)}$ by
\eqref{eqsa} and the Hermitian property of the scalar product.)

\begin{proposition}\label{proporder}
The relation $\leq$ is a partial order on the set of self-adjoint operators in
$L(\h)$. If $A,B\geq0$ and $\lambda\geq0$, then $A+B\geq0$ and $\lambda A\geq0$.
\end{proposition}

\begin{proof}
Reflexivity and transitivity, as well as the last statement, are immediate from
the definition. For antisymmetry, let $A\leq B$ and $B\leq A$, and put
$C=B-A$. Then $C$ is self-adjoint and $(x,Cx)=0$ for all $x$. The form $f_C$ is
Hermitian, i.e.\ symmetric in the real case, so the polarization identity
(\eqref{eqpolr} in the real case, \eqref{eqpolc} in the complex case) gives
$f_C=0$. In particular $\Vert Cy\Vert^2=f_C(Cy,y)=0$ for all $y$, so $C=0$.
\end{proof}

In the complex case self-adjointness need not be assumed in the definition of
positivity: it follows from the reality of $(x,Ax)$.

\begin{proposition}\label{propxaxreal}
Let $\h$ be complex and $A\in L(\h)$. If $(x,Ax)$ is real for all $x\in\h$,
then $A$ is self-adjoint. In particular, if $(x,Ax)\geq0$ for all $x$, then
$A$ is self-adjoint and positive.
\end{proposition}

\begin{proof}
The diagonal values $f_A(x,x)=(x,Ax)$ of the sesquilinear form $f_A$ are real,
so $f_A$ is Hermitian by Proposition~\ref{prophermf}, i.e.\ $A$ is
self-adjoint.
\end{proof}

\begin{remark}
Proposition~\ref{propxaxreal} fails in the real case: for the rotation $R$ by
$\pi/2$ in $\R^2$ we have $(x,Rx)=0\geq0$ for all $x$, but $R$ is not
self-adjoint (Remark~\ref{rempolreal}). This is why self-adjointness is part
of Definition~\ref{deforder}.
\end{remark}
\subsection{The norm of a self-adjoint operator}\label{subsecnormsa}

In this subsection we express the norm of a bounded self-adjoint operator
through its quadratic form $x\mapsto(x,Ax)$. Throughout, $\h\neq\{0\}$ is a
real or complex pre-Hilbert space.

\begin{lemma}[Parallelogram law]\label{lempar}
For all $x,y\in\h$,
\begin{equation}
 \Vert x+y\Vert^2+\Vert x-y\Vert^2=2\left(\Vert x\Vert^2+\Vert y\Vert^2\right).
 \label{eqpar}
\end{equation}
\end{lemma}

\begin{proof}
Add the identities \eqref{eqqexp} with $c=1$ and $c=-1$, for the form
$f(x,y)=(x,y)$.
\end{proof}

For a Hermitian form $f$ with quadratic form $q$, \eqref{eqqexp} with
$c=\pm1$ gives, in the real and in the complex case alike,
\be \mathrm{Re}\, f(x,y)=\tfrac14\big(q(x+y)-q(x-y)\big),\label{eqpolre}\ee
because $f(x,y)+f(y,x)=f(x,y)+\overline{f(x,y)}=2\,\mathrm{Re}\,f(x,y)$. In the
real case this is \eqref{eqpolr}.

\begin{proposition}\label{propxax}
Let $A$ be a bounded self-adjoint operator on a real or complex pre-Hilbert
space $\h$. Then
\begin{equation}
 \Vert A\Vert=\sup_{\Vert x\Vert=1}\vert(x,Ax)\vert.
 \label{eqnormsa}
\end{equation}
\end{proposition}

\begin{proof}
Denote the right-hand side of \eqref{eqnormsa} by $m$. By the
Cauchy--Bunyakovsky--Schwarz inequality (Lemma~\ref{lemcbs}),
$\vert(x,Ax)\vert\leq\Vert x\Vert\,\Vert Ax\Vert\leq\Vert A\Vert$ for
$\Vert x\Vert=1$, hence $m\leq\Vert A\Vert$. Moreover, by homogeneity,
\be \vert(z,Az)\vert\leq m\Vert z\Vert^2\qquad(z\in\h).\label{eqzaz}\ee

For the opposite inequality, consider the form $f_A(x,y)=(x,Ay)$, which is
Hermitian because $A$ is self-adjoint (Subsection~\ref{subsecprehilb}). Let
$x,y\in\h$ with $\Vert x\Vert=\Vert y\Vert=1$, and choose a scalar $c$ with
$\vert c\vert=1$ such that $\bar c\,(x,Ay)=\vert(x,Ay)\vert$ (take
$c=(x,Ay)/\vert(x,Ay)\vert$ if $(x,Ay)\neq0$, and $c=1$ otherwise; in the real
case $c=\pm1$). Put $x'=cx$. Then $\Vert x'\Vert=1$ and
$f_A(x',y)=(cx,Ay)=\bar c\,(x,Ay)=\vert(x,Ay)\vert$ is real. By
\eqref{eqpolre}, \eqref{eqzaz} and the parallelogram law \eqref{eqpar},
\[
 \begin{aligned}
 \vert(x,Ay)\vert&=\mathrm{Re}\,f_A(x',y)
 =\tfrac14\big((x'+y,A(x'+y))-(x'-y,A(x'-y))\big)\\
 &\leq\tfrac m4\big(\Vert x'+y\Vert^2+\Vert x'-y\Vert^2\big)
 =\tfrac m2\big(\Vert x'\Vert^2+\Vert y\Vert^2\big)=m .
 \end{aligned}
\]
Taking the supremum over unit vectors $x,y$ and using
Proposition~\ref{propfa}, we get $\Vert A\Vert=\Vert f_A\Vert\leq m$.
\end{proof}

\begin{corollary}\label{corposnorm}
Let $A$ be a bounded positive operator on a real or complex pre-Hilbert
space $\h$. Then
\begin{equation}
 \Vert A\Vert=\sup_{\Vert x\Vert=1}(x,Ax).
\end{equation}
\end{corollary}

\begin{proof}
By definition $A$ is self-adjoint and $(x,Ax)\geq0$ for all $x$, so
$\vert(x,Ax)\vert=(x,Ax)$, and the claim follows from
Proposition~\ref{propxax}.
\end{proof}

This expression of the operator norm through the quadratic form will be used
repeatedly below, in particular to control powers of $A$ and to justify the
convergence of operator series.

\begin{remark}
Self-adjointness cannot be dropped in Proposition~\ref{propxax}: for the
rotation $R$ by $\pi/2$ in $\R^2$ we have $(x,Rx)=0$ for all $x$, while
$\Vert R\Vert=1$ (Remark~\ref{rempolreal}). In the complex case, for
$A=\begin{pmatrix}0&1\\0&0\end{pmatrix}$ on $\C^2$ one has
$\sup_{\Vert x\Vert=1}\vert(x,Ax)\vert=\tfrac12<1=\Vert A\Vert$.
\end{remark}
\section{The square root lemma}\label{secsqrt}

In this section we prove the existence and uniqueness of the positive square
root of a positive operator, using the binomial series of
Subsection~\ref{subsecbinom} and the Cauchy product theorem for absolutely
convergent series in a Banach algebra (Theorem~\ref{thmcauchy} in
Appendix~\ref{appB}).

\begin{theorem}[Square root lemma]\label{thm:sqrt}
Let $A$ be a bounded positive operator on a real or complex Hilbert space
$\h$. Then there is a unique bounded positive operator $B$ such that
$B^2=A$. Furthermore, $B$ commutes with every bounded operator (linear or, if
$\h$ is complex, also antilinear) which commutes with $A$.
\end{theorem}

We write $B=\sqrt{A}$. Recall that ``positive'' includes ``self-adjoint''
(Definition~\ref{deforder}). We follow the method of
\cite[Ch.~VI.4, pp.~195--196]{reed}; as we shall see, it works equally well
for real Hilbert spaces.

\subsection{Monotone convergence lemma}\label{subsecmono}

The following lemma is often used to construct the square root of a positive
operator. Our construction of the square root does not need it, but it is used
later, in the proof of the right-continuity of the resolution of the identity
(Section~\ref{secresid}). We state it for self-adjoint, not necessarily
positive, operators.

Recall that a net $(A_\iota)_{\iota\in\mathcal I}$, indexed by a directed set
$\mathcal I$, converges to $A_0$ in the \emph{strong operator topology} if
$\Vert A_\iota x-A_0x\Vert\to0$ for every $x\in\h$, that is, for every
$x\in\h$ and $\epsilon>0$ there is $\iota_0\in\mathcal I$ such that
$\Vert A_\iota x-A_0x\Vert\leq\epsilon$ for all $\iota\geq\iota_0$.

\begin{lemma}[Monotone convergence]\label{lemmono}
Let $\h$ be a real or complex Hilbert space, and let
$(A_\iota)_{\iota\in\mathcal I}$ be a net of bounded self-adjoint operators on
$\h$ which is increasing, i.e.\ $\iota_1\leq\iota_2$ implies
$A_{\iota_1}\leq A_{\iota_2}$ in the sense of Definition~\ref{deforder}.
Assume that there is a bounded self-adjoint operator $B$ with $A_\iota\leq B$
for all $\iota\in\mathcal I$. Then there is a bounded self-adjoint operator
$A_0\leq B$ such that
\be (x,A_0x)=\sup_{\iota\in\mathcal I}(x,A_\iota x)\qquad(x\in\h),
 \label{eqmonosup}\ee
and $A_\iota\to A_0$ in the strong operator topology. Moreover
$A_\iota\leq A_0$ for all $\iota$; in particular, if $A_\iota\geq0$ for some
$\iota$, then $A_0\geq0$.

By passing to $-A_\iota$, the same holds for a decreasing net bounded from
below, with $\sup$ replaced by $\inf$.
\end{lemma}

\begin{proof}
A proof covering both the real and the complex case is in
\cite[Proposition~13, Ch.~V.46]{bourbaki}. For completeness we derive the
lemma from the results of Subsection~\ref{secpos}.

\emph{Step 1: a uniform bound.} Fix $\iota_1\in\mathcal I$ and put
$M=\max(\Vert A_{\iota_1}\Vert,\Vert B\Vert)$. For $\iota\geq\iota_1$ we have
$(x,A_{\iota_1}x)\leq(x,A_\iota x)\leq(x,Bx)$, hence
$\vert(x,A_\iota x)\vert\leq M\Vert x\Vert^2$, and therefore
$\Vert A_\iota\Vert\leq M$ by Proposition~\ref{propxax}. Since only indices
$\iota\geq\iota_1$ matter for limits and for the supremum in
\eqref{eqmonosup}, we may assume $\Vert A_\iota\Vert\leq M$ for all $\iota$.

\emph{Step 2: the limit operator.} For each $x$ the net of real numbers
$(x,A_\iota x)$ is increasing and bounded above by $(x,Bx)$, so it converges
to its supremum $q(x)$. The forms $f_\iota(x,y)=(x,A_\iota y)$ are Hermitian,
so by the polarization identity (\eqref{eqpolr} in the real case,
\eqref{eqpolc} in the complex case) $f_\iota(x,y)$ is a fixed linear
combination of values $(z,A_\iota z)$, and hence converges to some
$f(x,y)$ for all $x,y\in\h$. As a pointwise limit of Hermitian sesquilinear
forms, $f$ is a Hermitian sesquilinear form, $f(x,x)=q(x)$, and
$\vert f(x,y)\vert\leq M\Vert x\Vert\,\Vert y\Vert$. By
Proposition~\ref{propformop} there is a self-adjoint $A_0\in L(\h)$ with
$f=f_{A_0}$ and $\Vert A_0\Vert\leq M$. Then \eqref{eqmonosup} holds by
construction, and it implies $A_\iota\leq A_0\leq B$.

\emph{Step 3: strong convergence.} Put $C_\iota=A_0-A_\iota$. Then
$C_\iota\geq0$, $\Vert C_\iota\Vert\leq2M$, and $(x,C_\iota x)\to0$ for every
$x$. For a positive operator $C$ the form $(x,Cy)$ is Hermitian with
$(x,Cx)\geq0$, and the proof of Lemma~\ref{lemcbs} applies to it verbatim
(definiteness is not needed: if $(y,Cy)=0$, choose $\vert c\vert=1$ with
$c\,(x,Cy)=\vert(x,Cy)\vert$; then
$0\leq(x+tcy,C(x+tcy))=(x,Cx)+2t\vert(x,Cy)\vert$ for all real $t$, which
forces $(x,Cy)=0$). This gives
\be \vert(x,Cy)\vert^2\leq(x,Cx)\,(y,Cy)\qquad(x,y\in\h).
 \label{eqcbspos}\ee
Applying \eqref{eqcbspos} with $x$ replaced by $C_\iota x$ and $y=x$,
\[
 \Vert C_\iota x\Vert^4=\vert(C_\iota x,C_\iota x)\vert^2
 \leq(C_\iota x,C_\iota^2x)\,(x,C_\iota x)
 \leq\Vert C_\iota\Vert^3\Vert x\Vert^2\,(x,C_\iota x)
 \leq 8M^3\Vert x\Vert^2\,(x,C_\iota x)\to0 .
\]
Hence $A_\iota x\to A_0x$ for every $x\in\h$.
\end{proof}
\subsection{The binomial series for $\sqrt{1-x}$}\label{subsecbinom}

We want to construct the positive square root of a positive operator $A$ in a
way that mimics the construction of the square root of a positive number.
Efficient algorithms for square roots have been known since antiquity (the
Babylonian method, later described by Heron of Alexandria). Here we
deliberately use a different and, in practice, very inefficient method: a
power series. What matters to us is existence, not computational efficiency.
The strategy is to understand the scalar series well, and then to replace the
scalar variable by an operator and use the Cauchy product theorem for
absolutely convergent series in a Banach algebra (Appendix~\ref{appB}).

The Taylor series of $\sqrt{x}$ at $x=0$ cannot be used, since $\sqrt{x}$ is
not differentiable at $0$. Instead we expand at $x=1$, or equivalently expand
$\sqrt{1-x}$ at $x=0$. By the binomial theorem (see e.g.\
\cite[pp.~56--57]{knapp}), for $\vert x\vert<1$,
\begin{equation}
 \sqrt{1-x}=\sum_{n=0}^{\infty}(-1)^n\binom{1/2}{n}x^n
 =1-\frac12x-\frac18x^2-\frac1{16}x^3-\cdots,
 \label{eq1mx0}
\end{equation}
which can also be written as
\begin{equation}
 \sqrt{1-x}=1-\sum_{n=1}^{\infty}c_nx^n,
 \label{eq1mx}
\end{equation}
where
\begin{equation}
 c_n=-(-1)^n\binom{1/2}{n}=\frac{(2n-3)!!}{2^n\,n!}\qquad(n\geq1),
 \label{eqcn}
\end{equation}
with the convention $(-1)!!=1$. Indeed,
\[
 \binom{1/2}{n}=\frac{1}{n!}\cdot\frac12\left(-\frac12\right)\left(-\frac32\right)
 \cdots\left(\frac{3-2n}{2}\right)=(-1)^{n-1}\frac{(2n-3)!!}{2^n\,n!}.
\]

\begin{lemma}\label{lembinom}
The coefficients $c_n$ have the following properties.
\begin{enumerate}
\item[(i)] $c_n>0$ for all $n\geq1$, and
 \be \sum_{n=1}^{\infty}c_n=1.\label{eqcn1}\ee
 Consequently the series \eqref{eq1mx} converges absolutely and uniformly on
 $[-1,1]$, and \eqref{eq1mx} holds for all $x\in[-1,1]$.
\item[(ii)] Put $a_0=1$ and $a_n=-c_n$ for $n\geq1$. Then
 \be \sum_{k=0}^{n}a_ka_{n-k}=
 \begin{cases}1,&n=0,\\-1,&n=1,\\0,&n\geq2.\end{cases}
 \label{eqcauchycoef}\ee
\end{enumerate}
\end{lemma}

\begin{proof}
(i) Positivity is clear from \eqref{eqcn}. For $0\leq x<1$ and every $N$,
\eqref{eq1mx} gives
$\sum_{n=1}^{N}c_nx^n\leq\sum_{n=1}^{\infty}c_nx^n=1-\sqrt{1-x}\leq1$.
Letting $x\to1^-$ we get $\sum_{n=1}^{N}c_n\leq1$ for all $N$, so
$\sum_n c_n$ converges. Since $\vert c_nx^n\vert\leq c_n$ for
$\vert x\vert\leq1$, the Weierstrass test shows that the series in
\eqref{eq1mx} converges absolutely and uniformly on $[-1,1]$; its sum is
therefore continuous on $[-1,1]$, and so is $\sqrt{1-x}$. Both sides of
\eqref{eq1mx} agree on $(-1,1)$, hence, by continuity, also at $x=\pm1$.
Taking $x=1$ gives \eqref{eqcn1}.

(ii) For $\vert x\vert<1$ the series $\sum_n a_nx^n$ converges absolutely, so
its Cauchy square converges to its square:
$\sum_{n=0}^{\infty}\Big(\sum_{k=0}^{n}a_ka_{n-k}\Big)x^n
=\big(\sqrt{1-x}\big)^2=1-x$.
By uniqueness of the coefficients of a power series, \eqref{eqcauchycoef}
follows.
\end{proof}

Thus the numbers $c_n$ form a probability distribution on
$\{1,2,3,\dots\}$. In the operator setting we shall use exactly three
facts: $c_n\geq0$, $\sum_nc_n=1$, and the coefficient identity
\eqref{eqcauchycoef}.
\subsection{Preliminary facts}\label{subsecsqrtprelim}

\begin{lemma}\label{lemsqrtprelim}
Let $A\in L(\h)$ be self-adjoint.
\begin{enumerate}
\item[(i)] $\Vert A^2\Vert=\Vert A\Vert^2$.
\item[(ii)] If $A\geq0$, then $A^n\geq0$ for every integer $n\geq1$.
\item[(iii)] If $A\geq0$, then $A\leq I$ if and only if $\Vert A\Vert\leq1$;
 in this case $0\leq A^n\leq I$ for all $n\geq1$.
\end{enumerate}
\end{lemma}

\begin{proof}
(i) Since $(x,A^2x)=(Ax,Ax)=\Vert Ax\Vert^2\geq0$, the operator $A^2$ is
positive, and by Corollary~\ref{corposnorm}
$\Vert A^2\Vert=\sup_{\Vert x\Vert=1}\Vert Ax\Vert^2=\Vert A\Vert^2$.

(ii) All powers $A^n$ are self-adjoint. If $n=2m$, then
$(x,A^{2m}x)=(A^mx,A^mx)\geq0$; if $n=2m+1$, then
$(x,A^{2m+1}x)=(A^mx,A\,A^mx)\geq0$.

(iii) By Corollary~\ref{corposnorm}, $\Vert A\Vert=\sup_{\Vert x\Vert=1}(x,Ax)$,
and this is $\leq1$ if and only if $(x,Ax)\leq(x,x)$ for all $x$, i.e.\
$A\leq I$. In this case $A^n\geq0$ by (ii) and
$\Vert A^n\Vert\leq\Vert A\Vert^n\leq1$, so $A^n\leq I$ by what we have just
proved, applied to $A^n$.
\end{proof}

\subsection{Existence}\label{subsecsqrtexist}

\emph{Step 1: the case $0\leq A\leq I$.} Put $S=I-A$. Then $S$ is
self-adjoint and $0\leq S\leq I$, so by Lemma~\ref{lemsqrtprelim}(iii)
$\Vert S^n\Vert\leq1$ for all $n\geq1$. With the coefficients $c_n$ of
\eqref{eqcn}, we define
\begin{equation}
 \sqrt{A}:=I-\sum_{n=1}^{\infty}c_n(I-A)^n=I-\sum_{n=1}^{\infty}c_nS^n .
 \label{eqsqrA2}
\end{equation}
Since $c_n\geq0$ and $\sum_nc_n=1$ (Lemma~\ref{lembinom}), we have
$\sum_n\Vert c_nS^n\Vert\leq1$, so the series converges absolutely in the
Banach algebra $L(\h)$. Put $B=\sqrt{A}$.

\emph{$B$ is self-adjoint:} each partial sum is self-adjoint, because the
$c_n$ are real, and $(x,By)=\lim_N(x,B_Ny)=\lim_N(B_Nx,y)=(Bx,y)$, where
$B_N$ denotes the $N$-th partial sum.

\emph{$B$ is positive:} since $0\leq(x,S^nx)\leq\Vert x\Vert^2$ and
$c_n\geq0$,
\[
 (x,Bx)=\Vert x\Vert^2-\sum_{n=1}^{\infty}c_n(x,S^nx)
 \geq\Vert x\Vert^2-\sum_{n=1}^{\infty}c_n\Vert x\Vert^2=0 .
\]

\emph{$B^2=A$:} with $a_0=1$, $a_n=-c_n$ ($n\geq1$) and $S^0=I$ we have
$B=\sum_{n=0}^{\infty}a_nS^n$, an absolutely convergent series. By the Cauchy
product theorem (Theorem~\ref{thmcauchy}), since powers of $S$ commute,
\[
 B^2=\sum_{n=0}^{\infty}\Big(\sum_{k=0}^{n}a_ka_{n-k}\Big)S^n=I-S=A,
\]
where we used the coefficient identity \eqref{eqcauchycoef}.

\emph{Step 2: the general case.} If $A=0$, take $B=0$. Otherwise
$0\leq A/\Vert A\Vert\leq I$ by Lemma~\ref{lemsqrtprelim}(iii), and we put
\begin{equation}
 \sqrt{A}:=\Vert A\Vert^{1/2}\sqrt{A/\Vert A\Vert}
 =\Vert A\Vert^{1/2}\Big(I-\sum_{n=1}^{\infty}c_n\Big(I-\frac{A}{\Vert A\Vert}\Big)^n\Big).
 \label{eqsqrA3}
\end{equation}
By Step 1 this is a positive operator whose square is
$\Vert A\Vert\cdot A/\Vert A\Vert=A$.

(For $0\leq A\leq I$, \eqref{eqsqrA2} and \eqref{eqsqrA3} define the same
operator, by the uniqueness proved below.)

\subsection{Commutation property and uniqueness}\label{subsecsqrtuniq}

\emph{Commutation.} If $A=0$ there is nothing to prove, so let $A\neq0$, and let $T$ be a bounded linear operator, or, in the complex
case, a bounded antilinear operator, with $TA=AT$. Then $T$ commutes with
$S=I-A/\Vert A\Vert$ (here we use that $\Vert A\Vert$ is real, so that
$T(A/\Vert A\Vert)=(A/\Vert A\Vert)T$ also for antilinear $T$), hence with
every power $S^n$, and, since the coefficients $c_n$ and $\Vert A\Vert^{1/2}$
are real, with every partial sum $B_N$ of \eqref{eqsqrA3}. Since
$\Vert TX\Vert\leq\Vert T\Vert\,\Vert X\Vert$ and
$\Vert XT\Vert\leq\Vert X\Vert\,\Vert T\Vert$ for $X\in L(\h)$ (also for
antilinear $T$), and $B_N\to\sqrt{A}$ in norm, we get
$T\sqrt{A}=\lim_NTB_N=\lim_NB_NT=\sqrt{A}\,T$.

\emph{Uniqueness.} Let $B=\sqrt{A}$ be the operator constructed above, and let
$B'$ be a bounded positive operator with $B'^2=A$. Then
$B'A=B'^3=AB'$, so $B'$ commutes with $A$, and therefore, by the commutation
property, with $B$. Put $X=B-B'$; it is self-adjoint and commutes with $B$
and $B'$. Consider
\[
 C:=XBX,\qquad D:=XB'X .
\]
Both are self-adjoint, and positive, since $(x,XBXx)=(Xx,B\,Xx)\geq0$ and
similarly for $D$. Using commutativity,
\[
 C+D=X(B+B')X=(B-B')(B+B')X=(B^2-B'^2)X=(A-A)X=0 .
\]
Hence $0\leq C\leq C+D=0$, so $C=0$ by Proposition~\ref{proporder}, and
likewise $D=0$. Therefore $X^3=X(B-B')X=C-D=0$, and so $X^4=0$. By
Lemma~\ref{lemsqrtprelim}(i), applied to the self-adjoint operators $X$ and
$X^2$, $\Vert X\Vert^4=\Vert X^2\Vert^2=\Vert X^4\Vert=0$. Thus $B'=B$.
\qed
\section{Partial isometries and polar decomposition}\label{secpolar}

Throughout this section $\h$ and $\h'$ are Hilbert spaces, both real or both
complex, of arbitrary (finite or infinite) dimension. We use the spaces
$L(\h,\h')$ of bounded linear maps and, in the complex case, $L^a(\h,\h')$ of
bounded antilinear maps, together with the adjoint $T^*$, as in
Proposition~\ref{propadj}: $T^*\in L(\h',\h)$ if $T\in L(\h,\h')$, and
$T^*\in L^a(\h',\h)$ if $T\in L^a(\h,\h')$; in both cases $T^{**}=T$
(Remark~\ref{remadj}). All statements of this section hold, with the same
proofs, in the real and in the complex case, and for linear as well as
antilinear maps.

\subsection{Partial isometries}\label{subsecpartiso}

Let $T\in L(\h,\h')$ or $T\in L^a(\h,\h')$. Its kernel
$\mathrm{Ker}(T)=\{x\in\h:Tx=0\}$ is a closed subspace of $\h$, since $T$ is
continuous and maps subspaces to subspaces (also when it is antilinear).

\begin{definition}\label{defini}
The \emph{initial subspace} of $T$ is $\ini(T):=\mathrm{Ker}(T)^\perp$, and the
\emph{final subspace} of $T$ is $\fin(T):=\overline{T(\h)}$, the closure of the
range of $T$. The orthogonal projections onto $\ini(T)$ and $\fin(T)$ are
called the \emph{initial projection} (or \emph{support}) and the
\emph{final projection} of $T$.
\end{definition}

\begin{proposition}\label{prop:inifin}
$\ini(T)=\fin(T^*)$ and $\fin(T)=\ini(T^*)$.
\end{proposition}

\begin{proof}
(Adapted from \cite[Proposition~4, Ch.~V.41]{bourbaki}.) Let $y\in\h'$. By
\eqref{eqadjlin} in the linear case, and by \eqref{eqadjanti} in the
antilinear case, $(y,Tx)$ equals $(T^*y,x)$, resp.\ $\overline{(T^*y,x)}$, for
all $x\in\h$. Hence $y\perp T(\h)$ if and only if $T^*y\perp\h$, i.e.\ if and only
if $T^*y=0$. Thus $\fin(T)^\perp=T(\h)^\perp=\mathrm{Ker}(T^*)$, and, since
$\fin(T)$ is closed, $\fin(T)=\mathrm{Ker}(T^*)^\perp=\ini(T^*)$. Applying this
to $T^*$ and using $T^{**}=T$ gives $\fin(T^*)=\ini(T)$.
\end{proof}

\begin{definition}\label{defpartiso}
A map $U\in L(\h,\h')$ or $U\in L^a(\h,\h')$ is called a \emph{partial
isometry} if $\Vert Ux\Vert=\Vert x\Vert$ for all $x\in\ini(U)$.
\end{definition}

\begin{lemma}\label{lempartiso}
Let $U$ be a partial isometry with initial projection $E$. Then
$\Vert Ux\Vert=\Vert Ex\Vert$ for all $x\in\h$, so $\Vert U\Vert\leq1$.
Moreover $U(\h)=U(\ini(U))$ is closed, so $\fin(U)=U(\h)$, and $U$ maps
$\ini(U)$ isometrically onto $\fin(U)$.
\end{lemma}

\begin{proof}
Since $x-Ex\in\mathrm{Ker}(U)$, we have $Ux=UEx$, hence $\Vert Ux\Vert=\Vert Ex\Vert\leq\Vert x\Vert$
and $U(\h)=U(\ini(U))$. The restriction of $U$ to the closed, hence complete,
subspace $\ini(U)$ is isometric, so its image is complete and therefore closed
in $\h'$.
\end{proof}

\begin{proposition}\label{prop:partiso}
Let $U\in L(\h,\h')$ or $U\in L^a(\h,\h')$ be a partial isometry, and let $E$
(resp.\ $F$) be the orthogonal projection onto its initial (resp.\ final)
subspace. Then
\begin{enumerate}
\item[{\rm (i)}] $U^*$ is a partial isometry with initial projection $F$ and
 final projection $E$;
\item[{\rm (ii)}] $U^*U=E$ and $UU^*=F$.
\end{enumerate}
\end{proposition}

\begin{proof}
If $U$ is antilinear, so is $U^*$, while $U^*U$ and $UU^*$ are linear. In both
cases
\be (x,U^*Ux)=\Vert Ux\Vert^2\qquad(x\in\h):\label{eqxuux}\ee
in the linear case $(x,U^*Ux)=\overline{(U^*Ux,x)}=\overline{(Ux,Ux)}$ by
\eqref{eqadjlin}, and in the antilinear case $(x,U^*Ux)=(Ux,Ux)$ by
\eqref{eqadjanti}.

\emph{Step 1: $U^*U=E$.} Let $\mathcal M=\ini(U)$. If
$x\in\mathcal M^\perp=\mathrm{Ker}(U)$, then $U^*Ux=0=Ex$. If $x\in\mathcal M$,
then $(x,U^*Ux)=\Vert x\Vert^2$ by \eqref{eqxuux}, and
$\Vert U^*Ux\Vert\leq\Vert x\Vert$ because $\Vert U^*\Vert=\Vert U\Vert\leq1$
(Remark~\ref{remadj} and Lemma~\ref{lempartiso}). Hence
\[
 \Vert U^*Ux-x\Vert^2=\Vert U^*Ux\Vert^2-2\,\mathrm{Re}\,(x,U^*Ux)+\Vert x\Vert^2
 \leq\Vert x\Vert^2-2\Vert x\Vert^2+\Vert x\Vert^2=0,
\]
so $U^*Ux=x=Ex$. Since $\h=\mathcal M\oplus\mathcal M^\perp$, $U^*U=E$.

\emph{Step 2: proof of (i).} By Proposition~\ref{prop:inifin},
$\ini(U^*)=\fin(U)$ and $\fin(U^*)=\ini(U)$, so the initial and final
projections of $U^*$ are $F$ and $E$. Let $y\in\fin(U)$. By
Lemma~\ref{lempartiso}, $y=Ux$ for some $x\in\ini(U)$, and by Step~1,
$\Vert U^*y\Vert=\Vert U^*Ux\Vert=\Vert x\Vert=\Vert y\Vert$. Thus $U^*$ is a
partial isometry.

\emph{Step 3: $UU^*=F$.} Apply Step~1 to the partial isometry $U^*$, whose
adjoint is $U^{**}=U$ and whose initial projection is $F$ by (i).
\end{proof}
\subsection{Polar decomposition}\label{subsecpolar}

\paragraph{The absolute value of $T$.}
Let $T\in L(\h,\h')$, or $T\in L^a(\h,\h')$ in the complex case. The operator
$T^*T$ is linear (in the antilinear case it is a composition of two antilinear
maps).

\begin{lemma}\label{lemabsT}
$T^*T$ is a positive operator in $L(\h)$; more precisely, for all $x,y\in\h$,
\be (x,T^*Ty)=(Tx,Ty)\ \ \text{($T$ linear)},\qquad
    (x,T^*Ty)=(Ty,Tx)\ \ \text{($T$ antilinear)},\label{eqTsT}\ee
and in both cases $(x,T^*Ty)=(T^*Tx,y)$. Hence
\be \vert T\vert:=\sqrt{T^*T}\in L(\h)\label{eqabsT}\ee
is well defined (Theorem~\ref{thm:sqrt}), and
\be \Vert Tx\Vert=\Vert\,\vert T\vert x\Vert\quad(x\in\h),\qquad
 \mathrm{Ker}(T)=\mathrm{Ker}(\vert T\vert).\label{eqTT}\ee
\end{lemma}

\begin{proof}
In the linear case, by \eqref{eqadjlin},
$(x,T^*Ty)=\overline{(T^*Ty,x)}=\overline{(Ty,Tx)}=(Tx,Ty)$ and
$(T^*Tx,y)=(Tx,Ty)$. In the antilinear case, by \eqref{eqadjanti},
$(x,T^*Ty)=(Ty,Tx)$ and
$(T^*Tx,y)=\overline{(y,T^*Tx)}=\overline{(Tx,Ty)}=(Ty,Tx)$. Thus $T^*T$ is
self-adjoint, and taking $y=x$ gives $(x,T^*Tx)=\Vert Tx\Vert^2\geq0$; this is
\eqref{eqxuux} for a general $T$. Finally
$\Vert\,\vert T\vert x\Vert^2=(x,\vert T\vert^2x)=(x,T^*Tx)=\Vert Tx\Vert^2$.
\end{proof}

For self-adjoint $T\in L(\h)$ we have $T^*T=T^2$, so \eqref{eqabsT} reads
$\vert T\vert=\sqrt{T^2}$; this case is studied further in
Section~\ref{secabs}. Since $T^{**}=T$, we
also have $\vert T^*\vert=\sqrt{TT^*}\in L(\h')$.

Two elementary facts will be used repeatedly.
\begin{enumerate}
\item[(a)] If $A\in L(\h)$ is self-adjoint, then $\mathrm{Ker}(A)^\perp=\overline{A(\h)}$.
Indeed, by Proposition~\ref{prop:inifin}, $\ini(A)=\fin(A^*)=\fin(A)$.
\item[(b)] If $\mathcal M\subseteq\h$ is a closed subspace, then
$\h=\mathcal M\oplus\mathcal M^\perp$ and $\mathcal M^{\perp\perp}=\mathcal M$.
\end{enumerate}
For a closed subspace $\K$ we write $I_\K$ for the orthogonal projection onto $\K$.

\begin{proposition}[Polar decomposition]\label{prop:polar}
Let $T\in L(\h,\h')$, or $T\in L^a(\h,\h')$ in the complex case.
\begin{enumerate}
\item[{\rm (i)}] {\rm (Existence)} There is a partial isometry $U$ from $\h$ to $\h'$,
linear if $T$ is linear and antilinear if $T$ is antilinear, such that
\be T=U\vert T\vert\quad\text{and}\quad\mathrm{Ker}(U)=\mathrm{Ker}(\vert T\vert).\label{eqpolar}\ee
\item[{\rm (ii)}] {\rm (Uniqueness)} Conversely, suppose $T=VP$, where $P\in L(\h)$ is
positive, $V$ is a partial isometry of the same type (linear or antilinear) as
$T$, and $\mathrm{Ker}(V)=\mathrm{Ker}(P)$. Then $P=\vert T\vert$ and $V=U$.
\end{enumerate}
The representation $T=U\vert T\vert$ is called the \emph{polar decomposition} of
$T$. It has the following properties.
\begin{enumerate}
\item[{\rm (iii)}] $\mathrm{Ker}(U)=\mathrm{Ker}(\vert T\vert)=\mathrm{Ker}(T)$, the
initial subspace of $U$ is $\mathrm{Ker}(T)^\perp=\overline{\vert T\vert(\h)}$, and
the final subspace of $U$ is $U(\h)=\overline{T(\h)}=\mathrm{Ker}(T^*)^\perp$.
Thus $U$ maps $\mathrm{Ker}(T)^\perp$ isometrically onto $\mathrm{Ker}(T^*)^\perp$, and
\be U^*U=I_{\mathrm{Ker}(T)^\perp},\qquad UU^*=I_{\mathrm{Ker}(T^*)^\perp}.\label{equus}\ee
\item[{\rm (iv)}] $\vert T^*\vert=U\vert T\vert U^*$, and the polar decomposition of $T^*$ is
\be T^*=U^*\vert T^*\vert=U^*\big(U\vert T\vert U^*\big).\label{eqpolarstar}\ee
\end{enumerate}
\end{proposition}

The proof below is adapted from \cite[p.~366]{dixmier} and \cite[p.~68]{halmos}.

\begin{proof}
Put $\mathcal R:=\vert T\vert(\h)$ and $\mathcal M:=\overline{\mathcal R}$. By (a),
applied to the self-adjoint operator $\vert T\vert$, and by \eqref{eqTT},
\be \mathcal M=\mathrm{Ker}(\vert T\vert)^\perp=\mathrm{Ker}(T)^\perp,\qquad
\mathcal M^\perp=\mathrm{Ker}(\vert T\vert)=\mathrm{Ker}(T).\label{eqMker}\ee

\emph{Step 1: definition of $U$ on $\mathcal R$.} Define $U_0:\mathcal R\to\h'$ by
\be U_0(\vert T\vert x):=Tx\qquad(x\in\h).\label{eqPD}\ee
$U_0$ is well defined: if $\vert T\vert x=\vert T\vert x'$, then
$x-x'\in\mathrm{Ker}(\vert T\vert)=\mathrm{Ker}(T)$, so $Tx=Tx'$. It is linear if $T$
is linear and antilinear if $T$ is antilinear, since
$U_0\big(\vert T\vert x+c\,\vert T\vert y\big)=T(x+cy)=Tx+c\,Ty$ (resp.\
$Tx+\bar c\,Ty$). By \eqref{eqTT} it is isometric:
$\Vert U_0(\vert T\vert x)\Vert=\Vert Tx\Vert=\Vert\,\vert T\vert x\Vert$.

\emph{Step 2: extension to $\mathcal M$.} Let $z\in\mathcal M$ and choose
$z_n\in\mathcal R$ with $z_n\to z$. Since $U_0$ is additive and isometric,
$\Vert U_0z_n-U_0z_m\Vert=\Vert z_n-z_m\Vert$, so $(U_0z_n)$ is a Cauchy
sequence and converges in $\h'$; by the same estimate its limit does not
depend on the choice of $(z_n)$. We set $U_1z:=\lim_nU_0z_n$. Passing to the
limit, $U_1:\mathcal M\to\h'$ extends $U_0$, is linear (resp.\ antilinear),
and $\Vert U_1z\Vert=\Vert z\Vert$ for all $z\in\mathcal M$.

\emph{Step 3: definition of $U$ on $\h$; proof of (i).} Let $E=I_{\mathcal M}$ and
put $Ux:=U_1(Ex)$ for $x\in\h$, i.e.\ $U=U_1$ on $\mathcal M$ and $U=0$ on
$\mathcal M^\perp$. Then $U$ is linear (resp.\ antilinear) and bounded, and,
$U_1$ being isometric, $Ux=0$ if and only if $Ex=0$. By \eqref{eqMker},
\be \mathrm{Ker}(U)=\mathcal M^\perp=\mathrm{Ker}(\vert T\vert)=\mathrm{Ker}(T).\label{eqKerU}\ee
Hence, by (b), $\ini(U)=\mathcal M$, on which $U=U_1$ is isometric, so $U$ is
a partial isometry. For every $x$, $\vert T\vert x\in\mathcal R$, hence
$U\vert T\vert x=U_0\vert T\vert x=Tx$. This proves (i).

\emph{Step 4: proof of (iii).} The statements about $\mathrm{Ker}(U)$ and
$\ini(U)$ are \eqref{eqKerU} and \eqref{eqMker}. By Lemma~\ref{lempartiso},
$U(\h)=U(\mathcal M)$ is closed. It contains $T(\h)=U(\mathcal R)$, and, by
continuity of $U$, it is contained in $\overline{U(\mathcal R)}=\overline{T(\h)}$.
Therefore, using Proposition~\ref{prop:inifin},
\[
 U(\h)=\overline{T(\h)}=\fin(T)=\ini(T^*)=\mathrm{Ker}(T^*)^\perp .
\]
Now \eqref{equus} is Proposition~\ref{prop:partiso}(ii) applied to $U$.

\emph{Step 5: uniqueness; proof of (ii).} Let $T=VP$ be as in (ii). First,
$(VP)^*=PV^*$: in the linear case this is the usual rule, and in the
antilinear case $(y,VPx)=(Px,V^*y)=(x,PV^*y)$ for $x\in\h$, $y\in\h'$, by
\eqref{eqadjanti} and self-adjointness of $P$, which is the defining relation
\eqref{eqadjanti} for the adjoint of $VP$. By
Proposition~\ref{prop:partiso}(ii), $V^*V$ is the orthogonal projection onto
$\ini(V)=\mathrm{Ker}(V)^\perp=\mathrm{Ker}(P)^\perp=\overline{P(\h)}$, the last
equality by (a). Hence $V^*VP=P$ and
\[
 T^*T=PV^*VP=P^2 .
\]
Thus $P$ is a positive square root of $T^*T$, so $P=\vert T\vert$ by the
uniqueness part of Theorem~\ref{thm:sqrt}. Then $V\vert T\vert x=Tx=U\vert T\vert x$
for all $x$, so $V=U$ on $\mathcal R$, and by continuity on $\mathcal M$. On
$\mathcal M^\perp=\mathrm{Ker}(P)=\mathrm{Ker}(V)=\mathrm{Ker}(U)$ both vanish. By
(b), $V=U$.

\emph{Step 6: the adjoint; proof of (iv).} By Step~5 (with $V=U$, $P=\vert T\vert$),
$T^*=\vert T\vert U^*$. By \eqref{equus}, $U^*U=E$ is the projection onto
$\mathcal M=\overline{\vert T\vert(\h)}$, so $U^*U\vert T\vert=\vert T\vert$ and
\[
 T^*=\vert T\vert U^*=U^*U\vert T\vert U^*=U^*Q,\qquad Q:=U\vert T\vert U^*\in L(\h').
\]
($Q$ is linear, being a composition of linear maps, or of two antilinear maps
and a linear one.) $Q$ is positive. In the linear case,
$(y,Qy')=(U^*y,\vert T\vert U^*y')=(\vert T\vert U^*y,U^*y')=(Qy,y')$, by
\eqref{eqadjlin} and self-adjointness of $\vert T\vert$, and
$(y,Qy)=(U^*y,\vert T\vert U^*y)\geq0$. In the antilinear case,
\eqref{eqadjanti} gives
$(y,Qy)=(\vert T\vert U^*y,U^*y)=\overline{(U^*y,\vert T\vert U^*y)}\geq0$,
since $\vert T\vert\geq0$; as $\h'$ is then complex, $Q$ is self-adjoint by
Proposition~\ref{propxaxreal}. Moreover, using $U^*U\vert T\vert=\vert T\vert$ again,
\[
 Q^2=U\vert T\vert(U^*U\vert T\vert)U^*=(U\vert T\vert)(\vert T\vert U^*)=TT^*=(T^*)^*T^*.
\]
By the uniqueness part of Theorem~\ref{thm:sqrt}, $Q=\vert T^*\vert$, so
$T^*=U^*\vert T^*\vert$.

It remains to check that this is the polar decomposition of $T^*$. By
Proposition~\ref{prop:partiso}(i), $U^*$ is a partial isometry of the same type
as $T^*$, with initial subspace $\fin(U)=\mathrm{Ker}(T^*)^\perp$; hence, by (b),
$\mathrm{Ker}(U^*)=\mathrm{Ker}(T^*)$, which equals $\mathrm{Ker}(\vert T^*\vert)$ by
\eqref{eqTT} applied to $T^*$. By (ii), applied to $T^*$,
$T^*=U^*\vert T^*\vert$ is the polar decomposition of $T^*$.
\end{proof}

\begin{remark}
The kernel condition in (ii) cannot be replaced by
$\mathrm{Ker}(V)=\mathrm{Ker}(T)$. For example, in $\h=\h'=\R^2$ (or $\C^2$) let
$T=V=\mathrm{diag}(1,0)$ and $P=I$. Then $T=VP$, $V$ is a partial isometry and
$\mathrm{Ker}(V)=\mathrm{Ker}(T)$, but $P=I\neq\vert T\vert=\mathrm{diag}(1,0)$.
Another common normalisation \cite[3.11, p.~248]{conway} requires that
$T=W\vert T\vert$ with $W$ a partial isometry whose initial subspace is
$\mathrm{Ker}(T)^\perp$ and whose final subspace is $\overline{T(\h)}$. It leads to
the same operator: $U$ has these properties by (iii), and conversely such a
$W$ satisfies $\mathrm{Ker}(W)=\mathrm{Ker}(T)=\mathrm{Ker}(\vert T\vert)$, so $W=U$ by (ii).
\end{remark}
\medskip
\noindent\emph{Anti-Hermitian operators.}
An operator $T\in L(\h)$ is called \emph{anti-Hermitian} (or
\emph{skew-adjoint}) if $T^*=-T$. The bounded anti-Hermitian operators are
exactly the generators of the norm-continuous one-parameter groups
$t\mapsto e^{tT}$ of unitary operators (orthogonal operators in the real
case). Their polar decomposition has a special form, which is of particular
interest in the real case, where it produces a complex structure.

\begin{corollary}\label{corantiherm}
Let $T\in L(\h)$ (or, in the complex case, $T\in L^a(\h,\h)$) satisfy $T^*=-T$,
and let $T=J\vert T\vert$ be its polar decomposition. Then $\vert T^*\vert=\vert T\vert$,
$\mathrm{Ker}(T^*)=\mathrm{Ker}(T)$, and
\begin{enumerate}
\item[{\rm (i)}] $J^*=-J$;
\item[{\rm (ii)}] $J\vert T\vert=\vert T\vert J$;
\item[{\rm (iii)}] $J=0$ on $\mathrm{Ker}(T)$, $J$ maps $\mathrm{Ker}(T)^\perp$
 isometrically onto itself, and $J^2=-I$ on $\mathrm{Ker}(T)^\perp$; that is,
 $J^2=-E$, where $E=I_{\mathrm{Ker}(T)^\perp}$.
\end{enumerate}
\end{corollary}

\begin{proof}
Since $T^*=-T$, we have $\mathrm{Ker}(T^*)=\mathrm{Ker}(T)$ and
$TT^*=-T^2=T^*T$, hence $\vert T^*\vert=\sqrt{TT^*}=\sqrt{T^*T}=\vert T\vert$.
By Proposition~\ref{prop:polar}(iii),
\be \mathrm{Ker}(J)=\mathrm{Ker}(T),\qquad J^*J=E,\qquad JJ^*=I_{\mathrm{Ker}(T^*)^\perp}=E.
\label{eqJJ}\ee

(i) We compute the polar decomposition of $T^*$ in two ways. On the one hand,
by \eqref{eqpolarstar} it is $T^*=J^*\vert T^*\vert$. On the other hand,
$T^*=-T=(-J)\vert T\vert=(-J)\vert T^*\vert$, where $-J$ is a partial isometry
of the same type as $T^*$ with
$\mathrm{Ker}(-J)=\mathrm{Ker}(J)=\mathrm{Ker}(T)=\mathrm{Ker}(T^*)=\mathrm{Ker}(\vert T^*\vert)$,
the last equality by \eqref{eqTT}. By the uniqueness statement
Proposition~\ref{prop:polar}(ii), applied to $T^*$, we get $J^*=-J$.

(ii) By \eqref{eqpolarstar}, $\vert T^*\vert=J\vert T\vert J^*$, i.e.\
$\vert T\vert=J\vert T\vert J^*$. Multiplying on the right by $J$ and using
$J^*J=E$ gives $\vert T\vert J=J\vert T\vert E$. Since $E$ is the projection onto
$\mathrm{Ker}(T)^\perp=\mathrm{Ker}(\vert T\vert)^\perp$, we have $\vert T\vert E=\vert T\vert$
(both sides vanish on $\mathrm{Ker}(\vert T\vert)$ and agree on its complement).
Hence $\vert T\vert J=J\vert T\vert$.

(iii) By (i) and \eqref{eqJJ}, $J^2=-JJ^*=-E$. Since $\mathrm{Ker}(J)=\mathrm{Ker}(T)$,
$J=0$ on $\mathrm{Ker}(T)$. By Proposition~\ref{prop:polar}(iii), $J$ maps
$\mathrm{Ker}(T)^\perp$ isometrically onto $\mathrm{Ker}(T^*)^\perp=\mathrm{Ker}(T)^\perp$,
and there $J^2=-E=-I$.
\end{proof}

\begin{remark}
In the real case, (iii) says that $J$ restricted to $\mathrm{Ker}(T)^\perp$ is
an orthogonal complex structure, so $\mathrm{Ker}(T)^\perp$ becomes a complex
Hilbert space with $(\alpha+i\beta)x:=\alpha x+\beta Jx$; by (ii), $\vert T\vert$
is complex linear for this structure. In particular, if $\dim\h<\infty$, then
$\dim\mathrm{Ker}(T)^\perp$ is even, which recovers the familiar fact that a
real skew-symmetric matrix of odd order is singular.
\end{remark}
\section{Absolute value and positive part of a self-adjoint operator}\label{secabs}

Let $A\in L(\h)$ be self-adjoint. Then $A^2$ is positive, since
$(x,A^2x)=(Ax,Ax)\geq0$, and we define the \emph{absolute value} of $A$ by
\begin{equation}
 \vert A\vert:=\sqrt{A^2},
 \label{eqabsA}
\end{equation}
the unique positive square root of $A^2$ (Theorem~\ref{thm:sqrt}). For a
general, not necessarily self-adjoint, $T$ the absolute value
$\vert T\vert=\sqrt{T^*T}$ was introduced in Section~\ref{secpolar}; for
self-adjoint $A$ the two definitions agree, since $A^*A=A^2$.

\begin{proposition}\label{propabs}
Let $A\in L(\h)$ be self-adjoint. Then:
\begin{enumerate}
\item[(i)] $\vert A\vert$ commutes with every bounded linear operator (or, in
 the complex case, bounded antilinear operator) that commutes with $A$; in
 particular $\vert A\vert A=A\vert A\vert$.
\item[(ii)] $\Vert\,\vert A\vert x\Vert=\Vert Ax\Vert$ for all $x\in\h$;
 hence $\mathrm{Ker}\,\vert A\vert=\mathrm{Ker}\,A$ and
 $\Vert\,\vert A\vert\,\Vert=\Vert A\Vert$.
\item[(iii)] If $A\geq0$, then $\vert A\vert=A$.
\end{enumerate}
\end{proposition}

\begin{proof}
(i) If $T$ commutes with $A$, it commutes with $A^2$, and therefore, by
Theorem~\ref{thm:sqrt}, with $\sqrt{A^2}=\vert A\vert$.
(ii) Since $\vert A\vert$ and $A$ are self-adjoint,
$\Vert\,\vert A\vert x\Vert^2=(x,\vert A\vert^2x)=(x,A^2x)=\Vert Ax\Vert^2$.
(iii) If $A\geq0$, then $A$ is a positive square root of $A^2$, so
$A=\vert A\vert$ by uniqueness.
\end{proof}

\begin{remark}[The finite-dimensional case]
If $\dim\h<\infty$, there is an orthonormal basis of eigenvectors of $A$
(for a real symmetric matrix this is the spectral theorem for symmetric
matrices). If $A=\mathrm{diag}(\lambda_1,\dots,\lambda_n)$ in such a basis,
then $\mathrm{diag}(\vert\lambda_1\vert,\dots,\vert\lambda_n\vert)$ is a
positive operator whose square is $A^2=\mathrm{diag}(\lambda_1^2,\dots,\lambda_n^2)$,
so by uniqueness it equals $\vert A\vert$. In the same way, the square root of a
positive operator is obtained by taking the square roots of its (nonnegative)
eigenvalues. In infinite dimensions no eigenbasis need exist, which is why
we needed the series construction of Section~\ref{secsqrt}.
\end{remark}

\medskip
\noindent\emph{Positive and negative parts.}
For self-adjoint $A$ we define
\begin{equation}
 A^+:=\tfrac12\big(\vert A\vert+A\big),\qquad
 A^-:=\tfrac12\big(\vert A\vert-A\big),
 \label{eqApm}
\end{equation}
so that $A=A^+-A^-$ and $\vert A\vert=A^++A^-$. (The factor $\tfrac12$ is
chosen so that these identities hold; it plays no role for kernels.) In the
finite-dimensional picture above, $A^+$ keeps the positive eigenvalues of $A$
and replaces the negative ones by $0$.

\begin{proposition}\label{propApm}
Let $A\in L(\h)$ be self-adjoint, and let $E$ be the orthogonal projection onto
$\mathrm{Ker}\,A^+$. Then:
\begin{enumerate}
\item[(i)] $A^+$ and $A^-$ are self-adjoint, commute with each other and with
 every bounded linear (or antilinear) operator commuting with $A$, and
 $A^+A^-=A^-A^+=0$;
\item[(ii)] $E$ commutes with $A$ and $\vert A\vert$, and
 $A^-=\vert A\vert E$, $A^+=\vert A\vert(I-E)$;
\item[(iii)] $A^+\geq0$ and $A^-\geq0$; equivalently, $-\vert A\vert\leq A\leq\vert A\vert$.
\end{enumerate}
\end{proposition}

\begin{proof}
(i) Self-adjointness is clear, and the commutation statements follow from
Proposition~\ref{propabs}(i) (for antilinear operators, note that the
coefficients $\pm\tfrac12$ are real). Since $A$ and $\vert A\vert$ commute,
$4A^+A^-=(\vert A\vert+A)(\vert A\vert-A)=\vert A\vert^2-A^2=0$.

(ii) The operator $\vert A\vert$ commutes with $A^+$, hence maps
$\mathrm{Ker}\,A^+$ into itself; being self-adjoint, it also maps
$(\mathrm{Ker}\,A^+)^\perp$ into itself. Hence $\vert A\vert$ commutes with $E$, and
so does $A=A^+-A^-=2A^+-\vert A\vert$, because $A^+E=0=EA^+$ (the second
equality by taking adjoints). By (i), the range of $A^-$ lies in
$\mathrm{Ker}\,A^+$, so $EA^-=A^-$, and, taking adjoints, $A^-E=A^-$. Since
also $A^+E=0$,
\[
 \vert A\vert E=(A^++A^-)E=A^-,\qquad
 \vert A\vert(I-E)=\vert A\vert-A^-=A^+ .
\]

(iii) Since $E$ is a projection commuting with $\vert A\vert$,
$(x,A^-x)=(x,\vert A\vert Ex)=(Ex,\vert A\vert Ex)\geq0$, and similarly
$(x,A^+x)=((I-E)x,\vert A\vert(I-E)x)\geq0$.
\end{proof}

\medskip
\noindent\emph{Notation for the resolution of the identity.}
Let $A\in L(\h)$ be self-adjoint. For $\lambda\in\R$ we put
\begin{equation}
 A_\lambda:=A-\lambda I,\qquad
 A_\lambda^+:=\tfrac12\big(A_\lambda+\vert A_\lambda\vert\big),
 \label{eqAlambda}
\end{equation}
and denote by $\mathcal N_\lambda$ the kernel of $A_\lambda^+$:
\begin{equation}
 \mathcal N_\lambda:=\{x\in\h:A_\lambda^+x=0\}.
 \label{eqNlambda}
\end{equation}
Since $\lambda$ is real, every bounded linear or antilinear operator commuting
with $A$ commutes with $A_\lambda$, hence, by Proposition~\ref{propApm}(i),
with $A_\lambda^+$. These objects are used in Section~\ref{secresid} to
construct the resolution of the identity of $A$.
\section{Resolution of the identity: the construction}\label{secresid}

Throughout this section $A\in L(\h)$ is a fixed self-adjoint operator on a
real or complex Hilbert space $\h$, and we use the notation $A_\lambda$,
$A_\lambda^\pm$ and $\mathcal N_\lambda=\mathrm{Ker}(A_\lambda^+)$ of
Section~\ref{secabs}. We put
\be m:=\inf_{\Vert x\Vert=1}(x,Ax),\qquad M:=\sup_{\Vert x\Vert=1}(x,Ax);
\label{eqmM}\ee
by Proposition~\ref{propxax}, $\Vert A\Vert=\max(\vert m\vert,\vert M\vert)$.

\begin{definition}\label{defresid}
For $\lambda\in\R$ let $E_\lambda$ be the orthogonal projection onto
$\mathcal N_\lambda$. The family $\{E_\lambda\}_{\lambda\in\R}$ is called the
\emph{resolution of the identity} (or \emph{spectral family}) of $A$.
\end{definition}

In the finite-dimensional picture of Section~\ref{secabs}, $A_\lambda^+$ keeps
the eigenvalues $\lambda_i-\lambda>0$ of $A_\lambda$ and replaces the others by
$0$, so $E_\lambda$ is the projection onto the span of the eigenvectors of $A$
with eigenvalues $\lambda_i\leq\lambda$. The aim of this section is to prove
the following theorem.

\begin{theorem}\label{thmresid}
The resolution of the identity of $A$ has the following properties.
\begin{enumerate}
\item[{\rm (i)}] Each $E_\lambda$ commutes with every bounded linear (or, in
 the complex case, antilinear) operator that commutes with $A$; in particular
 $E_\lambda E_\mu=E_\mu E_\lambda$ and $AE_\lambda=E_\lambda A$.
\item[{\rm (ii)}] $A_\lambda E_\lambda\leq0$ and $A_\lambda(I-E_\lambda)\geq0$.
\item[{\rm (iii)}] If $\lambda<\mu$, then $E_\lambda\leq E_\mu$.
\item[{\rm (iv)}] $\lambda\mapsto E_\lambda$ is right-continuous in the strong
 operator topology, and has strong left limits.
\item[{\rm (v)}] $E_\lambda=0$ for $\lambda<m$, and $E_\lambda=I$ for $\lambda\geq M$.
\end{enumerate}
\end{theorem}

The proof occupies the rest of this section. We shall repeatedly use the
following simple observation: if $X\in L(\h)$ is self-adjoint, $X\geq0$, and
$P$ is an orthogonal projection commuting with $X$, then $XP$ is self-adjoint
and
\be XP\geq0,\qquad\text{since }(x,XPx)=(Px,XPx)\geq0. \label{eqXP}\ee
The same holds with $\geq$ replaced by $\leq$.

\subsection{Commutation properties and two basic inequalities}\label{subsecresid1}

\begin{lemma}\label{lemcommker}
Let $S\in L(\h)$ be self-adjoint, $E$ the orthogonal projection onto
$\mathrm{Ker}(S)$, and $C$ a bounded linear or antilinear operator with
$CS=SC$. Then $CE=EC$.
\end{lemma}

\begin{proof}
Taking adjoints in $CS=SC$ gives $SC^*=C^*S$ (in the antilinear case too, by
\eqref{eqadjanti}). Hence $C$ and $C^*$ map $\mathrm{Ker}(S)$ into itself. If
$x\perp\mathrm{Ker}(S)$ and $y\in\mathrm{Ker}(S)$, then $(y,Cx)$ is equal to
$(C^*y,x)$ or to $(x,C^*y)$, and in both cases vanishes since
$C^*y\in\mathrm{Ker}(S)$; thus $C$ maps $\mathrm{Ker}(S)^\perp$ into itself.
Writing $x=Ex+(I-E)x$, we get $ECx=CEx$.
\end{proof}

\begin{proof}[Proof of Theorem~\ref{thmresid}\,(i)--(ii)]
(i) If $C$ commutes with $A$, it commutes with $A_\lambda^+$
(Section~\ref{secabs}), hence with $E_\lambda$ by Lemma~\ref{lemcommker}. By
Proposition~\ref{propApm}(ii), applied to $A_\lambda$, $E_\lambda$ commutes with
$A_\lambda$, hence with $A$; therefore every $E_\mu$ commutes with $E_\lambda$.

(ii) By Proposition~\ref{propApm}(ii), applied to $A_\lambda$,
$A_\lambda^-=\vert A_\lambda\vert E_\lambda$ and
$A_\lambda^+=\vert A_\lambda\vert(I-E_\lambda)$. Since $A_\lambda^+E_\lambda=0$
and $A_\lambda^-E_\lambda=A_\lambda^-$,
\begin{align}
 A_\lambda E_\lambda&=(A_\lambda^+-A_\lambda^-)E_\lambda=-A_\lambda^-\leq0,
 \label{eqineq1}\\
 A_\lambda(I-E_\lambda)&=A_\lambda+A_\lambda^-=A_\lambda^+\geq0,
 \label{eqineq2}
\end{align}
by Proposition~\ref{propApm}(iii).
\end{proof}

\subsection{Monotonicity}\label{subsecresid2}

Recall that the product of two commuting orthogonal projections $P,Q$ is the
orthogonal projection onto $P(\h)\cap Q(\h)$.

\begin{proposition}\label{prop2}
If $\lambda<\mu$, then
\begin{equation}
 E_\lambda E_\mu=E_\mu E_\lambda=E_\lambda,
 \label{eqelml}
\end{equation}
i.e.\ $\mathcal N_\lambda\subseteq\mathcal N_\mu$. In particular
$E_\lambda\leq E_\mu$.
\end{proposition}

\begin{proof}
The projection $Q:=E_\lambda(I-E_\mu)$ commutes with $A$, $E_\lambda$ and
$E_\mu$. Multiplying \eqref{eqineq1} by $I-E_\mu$, and \eqref{eqineq2}
written for $\mu$ by $E_\lambda$, we get by \eqref{eqXP}
\[
 A_\lambda Q\leq0\leq A_\mu Q .
\]
Since $A_\mu-A_\lambda=(\lambda-\mu)I$, this gives $(\lambda-\mu)Q\geq0$. As
$\lambda-\mu<0$ and $Q\geq0$, we get $Q=0$ by Proposition~\ref{proporder},
i.e.\ $E_\lambda=E_\lambda E_\mu$. Finally,
$(x,E_\lambda x)=\Vert E_\lambda x\Vert^2=\Vert E_\lambda E_\mu x\Vert^2\leq\Vert E_\mu x\Vert^2=(x,E_\mu x)$.
\end{proof}

\subsection{Right-continuity}\label{subsecresid3}

\begin{proposition}\label{proprightcont}
For every $\lambda\in\R$ the strong limits
\[
 E_{\lambda+0}:=\mathop{s\text{-}\lim}_{\mu\to\lambda+}E_\mu,\qquad
 E_{\lambda-0}:=\mathop{s\text{-}\lim}_{\mu\to\lambda-}E_\mu
\]
exist and are orthogonal projections, and $E_{\lambda+0}=E_\lambda$.
\end{proposition}

\begin{proof}
\emph{Existence.} By Proposition~\ref{prop2}, $\mu\mapsto E_\mu$ is increasing
and $0\leq E_\mu\leq I$. Hence, by Lemma~\ref{lemmono} (its decreasing version
for $\mu\to\lambda+$, its increasing version for $\mu\to\lambda-$), both
strong limits exist, and they are self-adjoint. To see that $E_{\lambda+0}$ is
a projection, let $\lambda<\mu'<\mu$; then $E_{\mu'}E_\mu=E_{\mu'}$ by
\eqref{eqelml}. Letting $\mu'\to\lambda+$ gives $E_{\lambda+0}E_\mu=E_{\lambda+0}$,
and then letting $\mu\to\lambda+$ (using that $E_{\lambda+0}$ is bounded) gives
$E_{\lambda+0}^2=E_{\lambda+0}$. The same argument, with $\mu'<\mu<\lambda$ and
the limits taken in the order $\mu\to\lambda-$, then $\mu'\to\lambda-$, shows
that $E_{\lambda-0}$ is a projection.

\emph{Right-continuity.} Put $\Delta:=E_{\lambda+0}-E_\lambda$ and, for
$\mu>\lambda$, $E_{\lambda,\mu}:=E_\mu-E_\lambda$. By \eqref{eqelml},
$E_{\lambda,\mu}$ is an orthogonal projection, commuting with $A$, with
$E_\lambda E_{\lambda,\mu}=0$, $E_\mu E_{\lambda,\mu}=E_{\lambda,\mu}$ and
$(I-E_\lambda)E_{\lambda,\mu}=E_{\lambda,\mu}$. Letting $\mu\to\lambda+$ in the
first identity gives
\be E_\lambda\Delta=0.\label{eq18}\ee
Multiplying \eqref{eqineq1}, written for $\mu$, and \eqref{eqineq2} by
$E_{\lambda,\mu}$, \eqref{eqXP} gives
\[
 0\leq A_\lambda E_{\lambda,\mu}\leq(\mu-\lambda)E_{\lambda,\mu}\leq(\mu-\lambda)I,
\]
hence $\Vert A_\lambda E_{\lambda,\mu}\Vert\leq\mu-\lambda$ by
Corollary~\ref{corposnorm}. Since $E_{\lambda,\mu}x\to\Delta x$ for every $x$,
\[
 \Vert A_\lambda\Delta x\Vert=\lim_{\mu\to\lambda+}\Vert A_\lambda E_{\lambda,\mu}x\Vert
 \leq\lim_{\mu\to\lambda+}(\mu-\lambda)\Vert x\Vert=0 .
\]
Thus the range of $\Delta$ lies in $\mathrm{Ker}(A_\lambda)$. By
Proposition~\ref{propabs}(ii), $\mathrm{Ker}(A_\lambda)=\mathrm{Ker}\vert A_\lambda\vert$,
so $\mathrm{Ker}(A_\lambda)\subseteq\mathrm{Ker}(A_\lambda^+)=\mathcal N_\lambda$.
Hence $E_\lambda\Delta=\Delta$, and with \eqref{eq18}, $\Delta=0$.
\end{proof}

\subsection{The bounds $m$ and $M$}\label{subsecresid4}

\begin{proposition}\label{propmM}
With $m,M$ as in \eqref{eqmM},
\begin{align}
 E_\lambda&=0\quad\text{for all }\lambda<m,\label{eqm}\\
 E_\lambda&=I\quad\text{for all }\lambda\geq M.\label{eqM}
\end{align}
\end{proposition}

\begin{proof}
Let $\lambda<m$ and suppose $E_\lambda\neq0$. Choose $x$ with $\Vert x\Vert=1$
and $E_\lambda x=x$. By \eqref{eqineq1},
$(x,Ax)-\lambda=(x,A_\lambda E_\lambda x)\leq0$, so $m\leq(x,Ax)\leq\lambda$,
a contradiction.

Let $\lambda>M$ and suppose $E_\lambda\neq I$. Choose $x$ with $\Vert x\Vert=1$
and $E_\lambda x=0$. By \eqref{eqineq2},
$(x,Ax)-\lambda=(x,A_\lambda(I-E_\lambda)x)\geq0$, so $\lambda\leq(x,Ax)\leq M$,
a contradiction. Finally, $E_M=E_{M+0}=I$ by
Proposition~\ref{proprightcont}.
\end{proof}

This completes the proof of Theorem~\ref{thmresid}.

\medskip
\noindent\emph{Outlook.} The resolution of the identity is the basic
ingredient of the spectral theorem. In Section~\ref{secfc} we develop the
polynomial and the continuous functional calculus, in
Section~\ref{secresidspec} we relate $E_\lambda$ to the spectrum of $A$, and in
Sections~\ref{secspint} and~\ref{secborel} we pass to spectral integrals, the
spectral measure and the Borel functional calculus.

\section{Functional calculus}\label{secfc}

In this section we construct $f(A)$ for a self-adjoint $A\in L(\h)$, first for
real polynomials $f$ and then for real continuous functions $f$ on $[m,M]$.

\subsection{Polynomial functional calculus}\label{secpoly}

Throughout this section $A\in L(\h)$ is a fixed self-adjoint operator on a
real or complex Hilbert space $\h$, and $m\leq M$ are the bounds of its
quadratic form defined in \eqref{eqmM}. We shall use the following facts from
the previous sections:
\begin{itemize}
\item $mI\leq A\leq MI$, by the definition of $m$ and $M$, and
 $\Vert X\Vert=\sup_{\Vert x\Vert=1}\vert(x,Xx)\vert$ for self-adjoint $X$
 (Proposition~\ref{propxax});
\item the properties of the order $\leq$ (Proposition~\ref{proporder});
\item the square root lemma (Theorem~\ref{thm:sqrt}), in particular the
 commutation property of $\sqrt{X}$.
\end{itemize}
The interval $[m,M]$ is the natural domain for the functions $p$ that we
``apply'' to $A$; it contains the spectrum of $A$, but we shall not need the
notion of spectrum here. We begin with polynomials, where the construction is
purely algebraic.

For a real polynomial $p(t)=a_0+a_1t+\dots+a_nt^n$ we put
\begin{equation}
 p(A):=a_0I+a_1A+\dots+a_nA^n.
 \label{eqpA}
\end{equation}

\begin{lemma}\label{lemprodpos}
If $X,Y\in L(\h)$ are positive and $XY=YX$, then $XY$ is positive.
\end{lemma}

\begin{proof}
$XY$ is self-adjoint, since $(XY)^*=YX=XY$. By Theorem~\ref{thm:sqrt},
$R=\sqrt X$ commutes with $Y$, so $XY=RYR$ and
$(x,XYx)=(Rx,YRx)\geq0$.
\end{proof}

\begin{proposition}\label{proppoly}
Let $p,p_1,p_2$ be real polynomials.
\begin{enumerate}
\item[{\rm (i)}] $p(A)$ is self-adjoint.
\item[{\rm (ii)}] $(\alpha_1p_1+\alpha_2p_2)(A)=\alpha_1p_1(A)+\alpha_2p_2(A)$ for
 $\alpha_1,\alpha_2\in\R$, and $(p_1p_2)(A)=p_1(A)\,p_2(A)$.
\item[{\rm (iii)}] $p(A)$ commutes with every bounded linear (or, in the complex
 case, antilinear) operator that commutes with $A$.
\item[{\rm (iv)}] If $p_1(t)\leq p_2(t)$ for all $t\in[m,M]$, then
 $p_1(A)\leq p_2(A)$.
\item[{\rm (v)}] $\Vert p(A)\Vert\leq\max_{t\in[m,M]}\vert p(t)\vert$.
\end{enumerate}
\end{proposition}

\begin{proof}
(i) Each $A^k$ is self-adjoint and the coefficients are real.
(ii) This is immediate from \eqref{eqpA}, since powers of $A$ commute and
$A^jA^k=A^{j+k}$.
(iii) If $TA=AT$, then $TA^k=A^kT$ for all $k$. For antilinear $T$ we also use
that the coefficients $a_k$ are real, so that $T(a_kA^k)=a_kTA^k$.

(iv) By (ii) it suffices to show: if $p(t)\geq0$ on $[m,M]$, then
$p(A)\geq0$. If $m=M$, then $A-mI$ is self-adjoint with $(x,(A-mI)x)=0$ for
all $x$, so $A=mI$ by Proposition~\ref{proporder}, and $p(A)=p(m)I\geq0$.
Let $m<M$, and $p\neq0$. Factor $p$ over $\R$ into linear and irreducible
quadratic factors. A root $r\in(m,M)$ has even multiplicity, since otherwise
$p$ would change sign at $r$. Hence $p$ is a product of a constant $c$ and
factors of the following types:
\[
 (t-r)^2\ \ (r\in\R),\qquad (t-\alpha)^2+\beta^2\ \ (\beta\neq0),\qquad
 t-r\ \ (r\leq m),\qquad r-t\ \ (r\geq M).
\]
Each factor is positive on $(m,M)$ outside the finitely many roots of $p$, so
evaluating at such a point gives $c>0$. The corresponding operators are
positive:
$(A-rI)^2\geq0$ and $(A-\alpha I)^2+\beta^2I\geq0$ because squares of
self-adjoint operators are positive, and $A-rI\geq(m-r)I\geq0$ for $r\leq m$,
$rI-A\geq(r-M)I\geq0$ for $r\geq M$. These operators commute, so their product
$p(A)$ (with the factor $c>0$) is positive by repeated use of
Lemma~\ref{lemprodpos}.

(v) Let $c=\max_{[m,M]}\vert p\vert$. Then $-c\leq p(t)\leq c$ on $[m,M]$, so by
(iv) $-cI\leq p(A)\leq cI$, i.e.\ $\vert(x,p(A)x)\vert\leq c\Vert x\Vert^2$.
By Proposition~\ref{propxax}, $\Vert p(A)\Vert\leq c$.
\end{proof}

Thus $p\mapsto p(A)$ is an algebra homomorphism from real polynomials into
$L(\h)$ which preserves the order of functions on $[m,M]$ and is contractive
for the supremum norm on $[m,M]$; a proof along different lines is in
\cite[pp.~258--259]{kantorovich}. Property (v) is what allows us, in the next
subsection, to extend the calculus from polynomials to continuous functions.
\subsection{Continuous functional calculus}\label{seccont}

We keep the assumptions and notation of Subsection~\ref{secpoly}: $A\in L(\h)$ is
self-adjoint and $m\leq M$ are given by \eqref{eqmM}. By the Weierstrass
approximation theorem, every real-valued continuous function on $[m,M]$ is the
uniform limit of real polynomials (if $m=M$ this is trivial). Combined with the
norm estimate of Proposition~\ref{proppoly}(v), this allows us to extend the
polynomial calculus to continuous functions. Only real-valued functions are
considered: this is what makes the construction work equally well in real
Hilbert spaces.

\begin{proposition}\label{propcont}
Let $f$ be a real-valued continuous function on $[m,M]$, and let $(p_n)$ be a
sequence of real polynomials converging to $f$ uniformly on $[m,M]$. Then
$(p_n(A))$ converges in operator norm to a bounded self-adjoint operator, which
does not depend on the choice of $(p_n)$. Denote this limit by $f(A)$; for
polynomials it agrees with \eqref{eqpA}. For real-valued continuous functions
$f,f_1,f_2$ on $[m,M]$:
\begin{enumerate}
\item[{\rm (i)}] $f(A)$ is self-adjoint;
\item[{\rm (ii)}] $(\alpha_1f_1+\alpha_2f_2)(A)=\alpha_1f_1(A)+\alpha_2f_2(A)$
 for $\alpha_1,\alpha_2\in\R$;
\item[{\rm (iii)}] $(f_1f_2)(A)=f_1(A)\,f_2(A)$;
\item[{\rm (iv)}] $f(A)$ commutes with every bounded linear (or, in the complex
 case, antilinear) operator that commutes with $A$;
\item[{\rm (v)}] if $f_1(t)\leq f_2(t)$ for all $t\in[m,M]$, then
 $f_1(A)\leq f_2(A)$;
\item[{\rm (vi)}] $\Vert f(A)\Vert\leq\max_{t\in[m,M]}\vert f(t)\vert$.
\end{enumerate}
\end{proposition}

\begin{proof}
Write $\Vert g\Vert_\infty=\max_{[m,M]}\vert g\vert$. By
Proposition~\ref{proppoly}(ii),(v),
$\Vert p_n(A)-p_k(A)\Vert\leq\Vert p_n-p_k\Vert_\infty$, so $(p_n(A))$ is a
Cauchy sequence in the Banach space $L(\h)$. If $(q_n)$ is another
approximating sequence, then
$\Vert p_n(A)-q_n(A)\Vert\leq\Vert p_n-q_n\Vert_\infty\to0$, so the limit is
independent of the choice. Properties (i)--(vi) hold for polynomials by
Proposition~\ref{proppoly} and pass to norm limits: for (iii) use the
continuity of the product in $L(\h)$; for (iv), $\Vert TX\Vert\leq\Vert T\Vert\,\Vert X\Vert$
also for antilinear $T$; for (v), it suffices by (ii) to show that $g\geq0$ on $[m,M]$ implies
$g(A)\geq0$: if $p_n\to g$ uniformly and $\epsilon_n=\Vert p_n-g\Vert_\infty$, then
$p_n+\epsilon_n\geq0$ on $[m,M]$, so $p_n(A)+\epsilon_nI\geq0$, and letting
$n\to\infty$ gives $g(A)\geq0$; (vi) follows from (v) as in the polynomial
case. See also \cite[p.~260]{kantorovich}.
\end{proof}

For example, if $A\geq0$, then $m\geq0$ and $f(t)=\sqrt t$ is continuous on
$[m,M]$; by (iii) and (v), $f(A)$ is a positive square root of $A$, hence
$f(A)=\sqrt A$ by Theorem~\ref{thm:sqrt}. Similarly $\vert A\vert=f(A)$ for
$f(t)=\vert t\vert$, and $A^\pm=f_\pm(A)$ for
$f_\pm(t)=\max(\pm t,0)$ (Section~\ref{secabs}).

\section{Spectrum and the resolution of the identity}\label{secresidspec}

Let $A\in L(\h)$ be self-adjoint, with $m,M$ as in \eqref{eqmM}, and let
$\{E_\lambda\}$ be its resolution of the identity (Definition~\ref{defresid}).
Recall from Theorem~\ref{thmresid} that the $E_\lambda$ are commuting
orthogonal projections commuting with $A$, that $\lambda\mapsto E_\lambda$ is
increasing and right-continuous with strong left limits $E_{\lambda-0}$, and
that $E_\lambda=0$ for $\lambda<m$, $E_\lambda=I$ for $\lambda\geq M$. In this
section we relate $E_\lambda$ to the functional calculus and to the spectrum.

\subsection{The spectrum}\label{subsecspec}

The interval $[m,M]$ in Proposition~\ref{propcont}(vi) can be replaced by a
smaller set, the spectrum of $A$, which we now introduce.

\begin{definition}\label{defspec}
For self-adjoint $A\in L(\h)$, the \emph{spectrum} of $A$ is the set
\begin{equation}
 \sigma(A):=\{\lambda\in\R:\ \text{there are }x_n\in\h,\ \Vert x_n\Vert=1,\
 \text{with }(A-\lambda I)x_n\to0\}.
 \label{eqspec}
\end{equation}
Points $\lambda\in\R\setminus\sigma(A)$ are called \emph{regular values} of $A$.
\end{definition}

\begin{remark}
In general, \eqref{eqspec} defines the \emph{approximate point spectrum}. For
self-adjoint $A$ it coincides with the spectrum in the usual sense, the set of
real $\lambda$ for which $A-\lambda I$ has no bounded inverse; this is part
(iv) of the next proposition. Note that $\lambda$ is regular if and only if
$A-\lambda I$ is \emph{bounded below}: there is $c>0$ with
$\Vert(A-\lambda I)x\Vert\geq c\Vert x\Vert$ for all $x$.
\end{remark}

\begin{proposition}\label{prop3}
Let $A\in L(\h)$ be self-adjoint.
\begin{enumerate}
\item[{\rm (i)}] $\sigma(A)\subseteq[m,M]$.
\item[{\rm (ii)}] $m\in\sigma(A)$ and $M\in\sigma(A)$; in particular
 $\sigma(A)\neq\emptyset$ and $\Vert A\Vert=\max_{\lambda\in\sigma(A)}\vert\lambda\vert$.
\item[{\rm (iii)}] $\sigma(A)$ is closed, hence compact.
\item[{\rm (iv)}] $\lambda\in\R$ is a regular value if and only if
 $A-\lambda I$ has a bounded inverse $R_\lambda=(A-\lambda I)^{-1}\in L(\h)$.
\end{enumerate}
\end{proposition}

\begin{proof}
(i) If $\lambda<m$ and $\Vert x\Vert=1$, then
$\Vert(A-\lambda I)x\Vert\geq(x,(A-\lambda I)x)\geq m-\lambda>0$; similarly
for $\lambda>M$.
(ii) Put $B=MI-A\geq0$ and choose unit vectors $x_n$ with
$(x_n,Bx_n)\to0$. By \eqref{eqcbspos} with $x$ replaced by $Bx_n$ and $y=x_n$,
$\Vert Bx_n\Vert^4\leq(Bx_n,B^2x_n)(x_n,Bx_n)\leq\Vert B\Vert^3(x_n,Bx_n)\to0$,
so $M\in\sigma(A)$. For $m$ apply this to $-A$. The formula for $\Vert A\Vert$
then follows from (i) and Proposition~\ref{propxax}.
(iii) If $\Vert(A-\lambda I)x\Vert\geq c\Vert x\Vert$ for all $x$, then
$\Vert(A-\mu I)x\Vert\geq(c-\vert\mu-\lambda\vert)\Vert x\Vert$, so all $\mu$
with $\vert\mu-\lambda\vert<c$ are regular. Thus the set of regular values is
open.
(iv) If $R_\lambda$ exists, then $\Vert x\Vert\leq\Vert R_\lambda\Vert\,\Vert(A-\lambda I)x\Vert$,
so $\lambda$ is regular. Conversely, if $S=A-\lambda I$ is bounded below,
then $S$ is injective and has closed range (a Cauchy sequence $Sx_n$ forces
$(x_n)$ to be Cauchy). Since $S$ is self-adjoint, $S(\h)^\perp=\mathrm{Ker}(S)=\{0\}$
(Proposition~\ref{prop:inifin}), so $S(\h)=\h$, and $S^{-1}$ is bounded by
$1/c$. See also \cite[pp.~260--262]{kantorovich}.
\end{proof}

With the spectrum at hand, (vi) of Proposition~\ref{propcont} can be
partly sharpened: $\vert f(\lambda)\vert\leq\Vert f(A)\Vert$ for every
$\lambda\in\sigma(A)$. Indeed, if $x_n$ are as in \eqref{eqspec}, then
$p(A)x_n-p(\lambda)x_n\to0$ for every polynomial $p$ (since
$A^kx_n-\lambda^kx_n\to0$), hence, by uniform approximation, also
$f(A)x_n-f(\lambda)x_n\to0$, and therefore $\vert f(\lambda)\vert\leq\Vert f(A)\Vert$.
The reverse inequality, which gives \eqref{eqnormspec}, follows from the
spectral integral representation of $f(A)$ (Remark~\ref{remspintsigma}).

\subsection{The operators $A_\lambda^+$ in the functional calculus}\label{subsecAlplus}

For $\lambda\in\R$ let $e_\lambda^+$ be the continuous function
\begin{equation}
 e_\lambda^+(t)=\max(t-\lambda,0)=
 \begin{cases}0,&t\leq\lambda,\\ t-\lambda,&t>\lambda.\end{cases}
 \label{eqelplus}
\end{equation}

\begin{proposition}\label{propAlplus}
$\vert A_\lambda\vert=g_\lambda(A)$ with $g_\lambda(t)=\vert t-\lambda\vert$, and
$A_\lambda^+=e_\lambda^+(A)$. Consequently $E_\lambda$ is the orthogonal
projection onto $\mathrm{Ker}\,e_\lambda^+(A)$.
\end{proposition}

\begin{proof}
By Proposition~\ref{propcont}, $g_\lambda(A)$ is positive, since $g_\lambda\geq0$,
and $g_\lambda(A)^2=(g_\lambda^2)(A)=(A-\lambda I)^2$, since
$g_\lambda(t)^2=(t-\lambda)^2$. By the uniqueness of the positive square root
(Theorem~\ref{thm:sqrt}), $g_\lambda(A)=\sqrt{A_\lambda^2}=\vert A_\lambda\vert$.
Since $e_\lambda^+(t)=\tfrac12\big((t-\lambda)+\vert t-\lambda\vert\big)$, linearity
of the calculus gives $e_\lambda^+(A)=\tfrac12(A_\lambda+\vert A_\lambda\vert)=A_\lambda^+$.
\end{proof}

In the finite-dimensional picture, $e_\lambda^+(A)$ vanishes exactly on the
eigenvectors with eigenvalues $\leq\lambda$, in agreement with the description
of $E_\lambda$ in Section~\ref{secresid}.

\subsection{Spectrum, eigenvalues and jumps of $E_\lambda$}\label{subsecjumps}

For $\mu<\nu$ put $E_{\mu,\nu}:=E_\nu-E_\mu$; by \eqref{eqelml} this is an
orthogonal projection commuting with $A$.

\begin{lemma}\label{lemEmunu}
For $\mu<\nu$ we have $\mu E_{\mu,\nu}\leq AE_{\mu,\nu}\leq\nu E_{\mu,\nu}$.
Consequently, for every $\lambda\in\R$,
\be \Vert(A-\lambda I)E_{\mu,\nu}\Vert\leq\max(\vert\mu-\lambda\vert,\vert\nu-\lambda\vert).
\label{eqEmunu}\ee
\end{lemma}

\begin{proof}
Since $E_\nu E_{\mu,\nu}=E_{\mu,\nu}=(I-E_\mu)E_{\mu,\nu}$, multiplying
\eqref{eqineq1} (for $\nu$) and \eqref{eqineq2} (for $\mu$) by $E_{\mu,\nu}$
and using \eqref{eqXP} gives $A_\nu E_{\mu,\nu}\leq0\leq A_\mu E_{\mu,\nu}$,
which is the first claim. Hence
$(\mu-\lambda)E_{\mu,\nu}\leq(A-\lambda I)E_{\mu,\nu}\leq(\nu-\lambda)E_{\mu,\nu}$, so
$\vert(x,(A-\lambda I)E_{\mu,\nu}x)\vert\leq\max(\vert\mu-\lambda\vert,\vert\nu-\lambda\vert)\Vert x\Vert^2$,
and \eqref{eqEmunu} follows from Proposition~\ref{propxax}.
\end{proof}

We say that $E_\lambda$ is \emph{constant near} $\lambda_0$ if there is
$\epsilon>0$ such that $E_\mu=E_\nu$ for all $\mu,\nu\in(\lambda_0-\epsilon,\lambda_0+\epsilon)$,
and that $E_\lambda$ has a \emph{jump} at $\lambda_0$ if $E_{\lambda_0}\neq E_{\lambda_0-0}$.

\begin{proposition}\label{propjumps}
Let $\lambda_0\in\R$.
\begin{enumerate}
\item[{\rm (i)}] $\lambda_0$ is a regular value of $A$ if and only if $E_\lambda$
 is constant near $\lambda_0$. Consequently $\sigma(A)$ is the set of points
 near which $E_\lambda$ is not constant.
\item[{\rm (ii)}] $P:=E_{\lambda_0}-E_{\lambda_0-0}$ is the orthogonal projection
 onto $\mathrm{Ker}(A-\lambda_0I)$. In particular, $\lambda_0$ is an eigenvalue
 of $A$ if and only if $E_\lambda$ has a jump at $\lambda_0$.
\end{enumerate}
\end{proposition}

\begin{proof}
(i) Suppose $\Vert(A-\lambda_0I)x\Vert\geq c\Vert x\Vert$ for all $x$, with
$c>0$, and let $\lambda_0-c<\mu<\nu<\lambda_0+c$. If $E_{\mu,\nu}\neq0$, take a
unit vector $x$ in its range; by \eqref{eqEmunu},
$\Vert(A-\lambda_0I)x\Vert\leq\max(\vert\mu-\lambda_0\vert,\vert\nu-\lambda_0\vert)<c$,
a contradiction. Hence $E_\mu=E_\nu$.

Conversely, let $E_\mu=E_\nu$ for some $\mu<\lambda_0<\nu$, and put $F=E_\mu$.
Every $x$ splits orthogonally as $x=y+z$ with $y=Fx$, $z=(I-F)x$, and
$A_{\lambda_0}=A-\lambda_0I$ preserves this decomposition. By \eqref{eqineq1} for
$\mu$, $(y,A_{\lambda_0}y)=(y,A_\mu Fy)-(\lambda_0-\mu)\Vert y\Vert^2\leq-(\lambda_0-\mu)\Vert y\Vert^2$,
and by \eqref{eqineq2} for $\nu$ (note $I-F=I-E_\nu$),
$(z,A_{\lambda_0}z)\geq(\nu-\lambda_0)\Vert z\Vert^2$. By the
Cauchy--Bunyakovsky--Schwarz inequality, $\Vert A_{\lambda_0}y\Vert\geq(\lambda_0-\mu)\Vert y\Vert$
and $\Vert A_{\lambda_0}z\Vert\geq(\nu-\lambda_0)\Vert z\Vert$, so, with
$c=\min(\lambda_0-\mu,\nu-\lambda_0)>0$,
$\Vert A_{\lambda_0}x\Vert^2=\Vert A_{\lambda_0}y\Vert^2+\Vert A_{\lambda_0}z\Vert^2\geq c^2\Vert x\Vert^2$.
Thus $\lambda_0$ is regular.

(ii) $E_{\lambda_0-0}$ is an orthogonal projection (Proposition~\ref{proprightcont}),
and letting $\mu\to\lambda_0-$ in $E_\mu E_{\lambda_0}=E_{\lambda_0}E_\mu=E_\mu$
(see \eqref{eqelml}) shows that it commutes with $E_{\lambda_0}$ and satisfies
$E_{\lambda_0-0}E_{\lambda_0}=E_{\lambda_0-0}$; hence $P$ is an orthogonal
projection. If $Px=x$, then
$x=E_{\mu,\lambda_0}x$ for every $\mu<\lambda_0$ (as $P\leq E_{\mu,\lambda_0}$),
so by \eqref{eqEmunu}, $\Vert(A-\lambda_0I)x\Vert\leq(\lambda_0-\mu)\Vert x\Vert$
for all $\mu<\lambda_0$, i.e.\ $Ax=\lambda_0x$.

Conversely, let $Ax=\lambda_0x$. Then $p(A)x=p(\lambda_0)x$ for every
polynomial $p$, hence $f(A)x=f(\lambda_0)x$ for every continuous $f$, and in
particular $A_\mu^+x=e_\mu^+(\lambda_0)x$ by Proposition~\ref{propAlplus}. For
$\mu\geq\lambda_0$ this gives $A_\mu^+x=0$, so $E_{\lambda_0}x=x$. For
$\mu<\lambda_0$ it gives $x=(\lambda_0-\mu)^{-1}A_\mu^+x$, which is orthogonal to
$\mathcal N_\mu=\mathrm{Ker}\,A_\mu^+$ because $A_\mu^+$ is self-adjoint;
so $E_\mu x=0$, and letting $\mu\to\lambda_0-$, $E_{\lambda_0-0}x=0$. Hence
$Px=x$.
\end{proof}

A proof along different lines is in \cite[pp.~264--268]{kantorovich}. In the
edition cited, statement (ii) on p.~264 is formulated with ``regular value''
in place of ``eigenvalue''; this is corrected in the third Russian edition
(1984).
\section{Spectral integrals and the spectral measure}\label{secspint}

As before, $A\in L(\h)$ is self-adjoint, $m,M$ are given by \eqref{eqmM}, and
$\{E_\lambda\}$ is the resolution of the identity of $A$
(Theorem~\ref{thmresid}). In this
section we represent $f(A)$ as an integral with respect to $E_\lambda$, and
extend $E_\lambda$ to a projection-valued measure. Both steps are derived from the
results of the previous sections, in the real and in the complex case alike; for
the second one we also use standard facts about finite measures on the real line, which
are listed in Subsection~\ref{subsecspmeas}. Other proofs can be
found in the classic monograph of Kantorovich and Akilov \cite{kantorovich}
and in Schm\"udgen \cite{schmudgen}, which treat primarily complex Hilbert
spaces.

\begin{remark}The proofs in the book by Kantorovich and Akilov \cite{kantorovich}
are mostly detailed, but a number of steps are left to the reader.
\end{remark}

Fix $a<m$. For a partition $a=\lambda_0<\lambda_1<\dots<\lambda_n=M$ of
$[a,M]$ and points $\xi_k\in[\lambda_{k-1},\lambda_k]$, consider the
Riemann--Stieltjes sums
\be S=\sum_{k=1}^{n}f(\xi_k)\,\big(E_{\lambda_k}-E_{\lambda_{k-1}}\big).\label{eqRSsum}\ee
Here $f$ is a real-valued continuous function on $[m,M]$, extended
continuously to $[a,M]$ in an arbitrary way; since $E_\lambda=0$ for
$\lambda<m$, the extension does not affect the limit below. The starting
point $a<m$, rather than $m$ itself, is needed to capture a possible jump
$E_m-E_{m-0}$ of $E_\lambda$ at $m$.

\begin{proposition}\label{propspint}
Let $f$ be a real-valued continuous function on $[m,M]$.
\begin{enumerate}
\item[{\rm (i)}] As the mesh $\max_k(\lambda_k-\lambda_{k-1})$ tends to $0$, the
 sums \eqref{eqRSsum} converge in operator norm to $f(A)$:
 \be f(A)=\int_{a}^{M}f(\lambda)\,dE_\lambda .\label{eqfAint}\ee
\item[{\rm (ii)}] For every $x\in\h$, the function $\lambda\mapsto(x,E_\lambda x)$ is
 nondecreasing and right-continuous, and
 \be (x,f(A)x)=\int_a^Mf(\lambda)\,d(x,E_\lambda x),\qquad
 \Vert f(A)x\Vert^2=\int_a^Mf(\lambda)^2\,d(x,E_\lambda x),\label{eqnA}\ee
 where the integrals are ordinary (scalar) Riemann--Stieltjes integrals.
\end{enumerate}
\end{proposition}

\begin{proof}
(i) Put $P_k:=E_{\lambda_k}-E_{\lambda_{k-1}}$ and $\delta:=\max_k(\lambda_k-\lambda_{k-1})$.
By \eqref{eqelml} the $P_k$ are pairwise orthogonal projections; they commute with
$A$, and $\sum_kP_k=E_M-E_a=I$. Hence, for real numbers $c_1,\dots,c_n$ and $x\in\h$,
\[
 \Big\Vert\sum_kc_kP_kx\Big\Vert^2=\sum_kc_k^2\Vert P_kx\Vert^2
 \leq\max_kc_k^2\,\Vert x\Vert^2 .
\]
Let $D:=\sum_k\xi_kP_k$. The vectors $(A-\xi_kI)P_kx=P_k(A-\xi_kI)P_kx$ are pairwise
orthogonal, and $\Vert(A-\xi_kI)P_k\Vert\leq\delta$ by \eqref{eqEmunu}, so
\[
 \Vert(A-D)x\Vert^2=\sum_k\Vert(A-\xi_kI)P_kx\Vert^2
 \leq\delta^2\sum_k\Vert P_kx\Vert^2=\delta^2\Vert x\Vert^2 .
\]
Thus $\Vert A-D\Vert\leq\delta$, and $D\to A$ in operator norm as $\delta\to0$.
Consequently $p(D)\to p(A)$ in operator norm for every real polynomial $p$, and
$p(D)=\sum_kp(\xi_k)P_k$, because the $P_k$ are pairwise orthogonal with sum $I$.

Now let $f$ be continuous on $[a,M]$ and let $\epsilon>0$. By the Weierstrass theorem
there is a real polynomial $p$ with $\vert f-p\vert\leq\epsilon$ on $[a,M]$. For the sum $S$
in \eqref{eqRSsum} the first estimate gives $\Vert S-p(D)\Vert\leq\epsilon$, and
$\Vert p(A)-f(A)\Vert\leq\epsilon$ by Proposition~\ref{propcont}(vi). Hence
$\Vert S-f(A)\Vert\leq2\epsilon+\Vert p(D)-p(A)\Vert$, which is smaller than
$3\epsilon$ when $\delta$ is small enough. This proves \eqref{eqfAint}.

(ii) The first statement follows from Theorem~\ref{thmresid}(iii),(iv). Since
\[
 (x,Sx)=\sum_kf(\xi_k)\big((x,E_{\lambda_k}x)-(x,E_{\lambda_{k-1}}x)\big),
\]
the first formula in \eqref{eqnA} follows from \eqref{eqfAint}, and the second from the first applied to
$f^2$, since $\Vert f(A)x\Vert^2=(x,f(A)^2x)=(x,f^2(A)x)$ by
Proposition~\ref{propcont}.
\end{proof}

The argument in (i) uses only Lemma~\ref{lemEmunu} and the continuous functional
calculus. For another proof see \cite[p.~274]{kantorovich}. Note that the second formula in \cite[p.~270]{kantorovich} has the
operator norm $\Vert f(A)\Vert$ instead of $\Vert f(A)x\Vert$ on the left-hand
side.

\begin{remark}\label{remspintsigma}
By Proposition~\ref{propjumps}(i), $E_\lambda$ is constant on every interval of
regular values. Hence only the values of $f$ on $\sigma(A)$ contribute to
\eqref{eqfAint} and \eqref{eqnA}: the Stieltjes measure
$d(x,E_\lambda x)$ is concentrated on $\sigma(A)$, and \eqref{eqnA} gives
$\Vert f(A)x\Vert^2\leq\max_{\sigma(A)}f^2\cdot(x,E_Mx-E_ax)=\max_{\sigma(A)}f^2\cdot\Vert x\Vert^2$.
Together with the inequality $\vert f(\lambda)\vert\leq\Vert f(A)\Vert$
($\lambda\in\sigma(A)$) of Subsection~\ref{subsecspec}, this proves
\be \Vert f(A)\Vert=\max_{\lambda\in\sigma(A)}\vert f(\lambda)\vert;
\label{eqnormspec}\ee
in particular $f(A)$ depends only on the restriction of $f$ to $\sigma(A)$.
\end{remark}

\subsection{Spectral measure}\label{subsecspmeas}

\begin{definition}\label{defspmeas}
Let $\mathcal B$ be a $\sigma$-algebra of subsets of a set $\Omega$. A
\emph{spectral measure} (or \emph{projection-valued measure}) on $\mathcal B$
is a map $E$ from $\mathcal B$ to the orthogonal projections on a real or
complex Hilbert space $\h$ such that
\begin{enumerate}
\item[{\rm (i)}] $E(\emptyset)=0$ and $E(\Omega)=I$;
\item[{\rm (ii)}] $E$ is countably additive: for every sequence
 $(\Delta_n)$ of pairwise disjoint sets in $\mathcal B$,
 \be E\Big(\bigcup_{n=1}^\infty\Delta_n\Big)=\sum_{n=1}^\infty E(\Delta_n),\ee
 the series converging in the strong operator topology;
\item[{\rm (iii)}] $E(\Delta_1\cap\Delta_2)=E(\Delta_1)E(\Delta_2)$ for all
 $\Delta_1,\Delta_2\in\mathcal B$.
\end{enumerate}
\end{definition}

For every $x\in\h$, $\Delta\mapsto(x,E(\Delta)x)=\Vert E(\Delta)x\Vert^2$ is then
an ordinary finite positive measure on $\mathcal B$, of total mass
$\Vert x\Vert^2$.

We use the following standard facts about Borel measures on $\R$.
\begin{enumerate}
\item[{\rm M1.}] If $F\colon\R\to[0,\infty)$ is nondecreasing, bounded and right-continuous,
 with $F(\lambda)\to0$ as $\lambda\to-\infty$, there is a unique finite measure $\mu$ with
 $\mu((-\infty,\lambda])=F(\lambda)$ for all $\lambda$ (the Lebesgue--Stieltjes measure of $F$).
\item[{\rm M2.}] Two finite (positive, signed or complex) measures which agree on all intervals $(-\infty,\lambda]$ are equal.
\item[{\rm M3.}] The dominated convergence theorem.
\end{enumerate}

\begin{proposition}\label{propspmeas}
Let $\{E_\lambda\}$ be the resolution of the identity of $A$. There is a unique
spectral measure $E$ on the $\sigma$-algebra $\mathcal B(\R)$ of Borel subsets
of $\R$ such that
\be E\big((-\infty,\lambda]\big)=E_\lambda\qquad(\lambda\in\R).\label{eqEmeas}\ee
It satisfies $E\big((\mu,\nu]\big)=E_\nu-E_\mu$,
$E\big(\{\lambda\}\big)=E_\lambda-E_{\lambda-0}$, and
$E\big(\R\setminus\sigma(A)\big)=0$. Moreover, if $C$ is a bounded linear (or,
in the complex case, antilinear) operator commuting with $A$, then
$CE(\Delta)=E(\Delta)C$ for every Borel set $\Delta$.
\end{proposition}

\begin{proof}
\emph{Step 1: scalar measures.} For $x\in\h$ let $\mu_x$ be the measure M1 for
$F(\lambda)=(x,E_\lambda x)$. It exists by Theorem~\ref{thmresid}, and its total mass is
$\Vert x\Vert^2$, since $E_M=I$. For $x,y\in\h$ we define $\mu_{x,y}$ by polarization,
\[
 \mu_{x,y}:=\tfrac14\big(\mu_{x+y}-\mu_{x-y}\big)\quad(\mathbb F=\R),\qquad
 \mu_{x,y}:=\tfrac14\sum_{k=0}^3i^{-k}\mu_{x+i^ky}\quad(\mathbb F=\C).
\]
This is a finite signed (resp.\ complex) measure, and by Lemma~\ref{lempol}
\be \mu_{x,y}\big((-\infty,\lambda]\big)=(x,E_\lambda y)\qquad(\lambda\in\R).\label{eqmuxy}\ee
The right-hand side is a Hermitian sesquilinear form in $(x,y)$. By M2 the same
is true of $\mu_{x,y}(\Delta)$ for every Borel set $\Delta$, and $\mu_{x,x}=\mu_x$.

\emph{Step 2: the operators $T_g$.} Let $g$ be a bounded real-valued Borel function on
$\R$, and put $\Vert g\Vert_\infty=\sup\vert g\vert$. By Step~1,
$f_g(x,y):=\int_\R g\,d\mu_{x,y}$ is a Hermitian sesquilinear form, and we have
$\vert f_g(x,x)\vert\leq\Vert g\Vert_\infty\Vert x\Vert^2$. The proof of
Proposition~\ref{propxax} uses only the Hermitian form of the operator and
gives $\vert f_g(x,y)\vert\leq\Vert g\Vert_\infty\Vert x\Vert\,\Vert y\Vert$.
By Proposition~\ref{propformop} there is a unique self-adjoint $T_g\in L(\h)$ with
\be (x,T_gy)=\int_\R g\,d\mu_{x,y}\qquad(x,y\in\h),\label{eqTg}\ee
and $\Vert T_g\Vert\leq\Vert g\Vert_\infty$. Clearly $g\mapsto T_g$ is linear over $\R$, and by
\eqref{eqmuxy} $T_g=E_\lambda$ if $g$ is the characteristic function of $(-\infty,\lambda]$; also $T_1=I$.

\emph{Step 3: $T_gT_h=T_{gh}$.} Fix $\nu\in\R$. The measures
$\Delta\mapsto\mu_{x,E_\nu y}(\Delta)$ and $\Delta\mapsto\mu_{x,y}(\Delta\cap(-\infty,\nu])$
agree on the intervals $(-\infty,\lambda]$, because $E_\lambda E_\nu=E_{\min(\lambda,\nu)}$ by
\eqref{eqelml}. Hence they are equal by M2, and integrating $g$ we get
\[
 (T_gx,E_\nu y)=(x,T_gE_\nu y)=\int_{(-\infty,\nu]}g\,d\mu_{x,y} .
\]
The left-hand side is $\mu_{T_gx,y}((-\infty,\nu])$. Since $\nu$ is arbitrary, M2 shows
that $\mu_{T_gx,y}(\Delta)=\int_\Delta g\,d\mu_{x,y}$ for every Borel set $\Delta$. Integrating a
second bounded Borel function $h$, we obtain
$(x,T_gT_hy)=(T_gx,T_hy)=\int_\R hg\,d\mu_{x,y}=(x,T_{gh}y)$.

\emph{Step 4: the spectral measure.} Put $E(\Delta):=T_{\chi_\Delta}$, where $\chi_\Delta$ is the
characteristic function of $\Delta$. By Step~3, $E(\Delta)$ is a self-adjoint
idempotent, i.e.\ an orthogonal projection, and
$E(\Delta_1)E(\Delta_2)=E(\Delta_1\cap\Delta_2)$. Moreover $E(\emptyset)=0$, $E(\R)=I$, and
\eqref{eqEmeas} holds by Step~2. If the $\Delta_n$ are pairwise disjoint with union
$\Delta$, and $\Delta'_N:=\bigcup_{n>N}\Delta_n$, then
\[
 \Big\Vert E(\Delta)x-\sum_{n=1}^NE(\Delta_n)x\Big\Vert^2
 =\Vert E(\Delta'_N)x\Vert^2=\mu_x(\Delta'_N)\to0 ,
\]
so $E$ is countably additive. If $E'$ is another spectral measure satisfying
\eqref{eqEmeas}, then $(x,E'(\Delta)x)=\mu_x(\Delta)=(x,E(\Delta)x)$ by M2, hence
$E'(\Delta)=E(\Delta)$ by Proposition~\ref{proporder}.

\emph{Step 5: the remaining statements.} The formulas
for $E((\mu,\nu])$ and $E(\{\lambda\})$ follow from \eqref{eqEmeas} and
countable additivity, and $E(\R\setminus\sigma(A))=0$ follows from
Proposition~\ref{propjumps}(i), since $\R\setminus\sigma(A)$ is a countable
union of open intervals on which $E_\lambda$ is constant. For the commutation
property, let $\mathcal C$ be the family of Borel sets $\Delta$ with
$CE(\Delta)=E(\Delta)C$. It contains all intervals $(-\infty,\lambda]$ by
Theorem~\ref{thmresid}(i); it is closed under complements, since
$E(\R\setminus\Delta)=I-E(\Delta)$; under finite intersections, by (iii);
and under countable disjoint unions, since $C$ is continuous and additive (also
when it is antilinear), so that $C\sum_nE(\Delta_n)x=\sum_nCE(\Delta_n)x$.
Hence $\mathcal C$ is a $\sigma$-algebra containing all intervals
$(-\infty,\lambda]$, and therefore $\mathcal C=\mathcal B(\R)$.
\end{proof}

\begin{remark}\label{remnocompl}
The proof is the same in the real and in the complex case. In the real case it uses only
real-valued functions, real signed measures and the real polarization identity; no complexification
is involved. For the complex case see also \cite[pp.~68--69]{schmudgen}.
\end{remark}
\section{Borel functional calculus}\label{secborel}
\subsection{The calculus}\label{subsecborelcalc}

Let $A\in L(\h)$ be self-adjoint, with $m,M$ as in \eqref{eqmM}. We write
$E_A$ for the spectral measure of $A$ on the Borel $\sigma$-algebra
$\mathcal B(\R)$ given by Proposition~\ref{propspmeas}, so that
$E_A((-\infty,\lambda])=E_\lambda$ and $E_A(\R\setminus\sigma(A))=0$. Let
$\mathcal B_b(\R)$ denote the algebra of bounded real-valued Borel functions on
$\R$, with the supremum norm $\Vert g\Vert_\infty=\sup_{\lambda\in\R}\vert g(\lambda)\vert$.

The continuous functional calculus of Subsection~\ref{seccont} assigns an operator
$f(A)$ to every real continuous function $f$ on $[m,M]$. Using the spectral
measure, it extends to all bounded Borel functions. For the complex case see also
\cite[Thm VII.2]{reed}. The Borel calculus on real Hilbert spaces is stated
explicitly in \cite[Thm 7.3]{haase}, where the main proof uses complexification. The
proof below does not: it relies on the operators $T_g$ constructed
in the proof of Proposition~\ref{propspmeas} directly from $E_\lambda$.

\begin{proposition}[Borel functional calculus]\label{propborel}
There is a unique map
\[
 \Phi_A:\mathcal B_b(\R)\to L(\h),\qquad g\mapsto g(A),
\]
with the following properties:
\begin{enumerate}
\item[{\rm (i)}] \emph{Extension.} If $g\in\mathcal B_b(\R)$ is continuous on
 $[m,M]$, then $g(A)$ is the operator of Proposition~\ref{propcont} associated
 with $g|_{[m,M]}$; in particular $1(A)=I$, and $g(A)=A$ whenever
 $g(\lambda)=\lambda$ for $\lambda\in[m,M]$.
\item[{\rm (ii)}] \emph{Algebra homomorphism.} $\Phi_A$ is linear (over $\R$) and
 multiplicative: $(gh)(A)=g(A)h(A)$.
\item[{\rm (iii)}] \emph{Bounded convergence.} If $(g_n)$ is a sequence in
 $\mathcal B_b(\R)$ with $\sup_n\Vert g_n\Vert_\infty<\infty$ and
 $g_n(\lambda)\to g(\lambda)$ for every $\lambda\in\R$, then $g_n(A)x\to g(A)x$
 for every $x\in\h$.
\end{enumerate}
Moreover, for all $g,h\in\mathcal B_b(\R)$ and $x\in\h$:
\begin{enumerate}
\item[{\rm (iv)}] $g(A)$ is self-adjoint, and
 \be\begin{aligned}
 g(A)&=\int_\R g(\lambda)\,dE_A(\lambda),\\
 (x,g(A)x)&=\int_\R g(\lambda)\,d(x,E_A(\lambda)x),\\
 \Vert g(A)x\Vert^2&=\int_\R g(\lambda)^2\,d(x,E_A(\lambda)x),
 \end{aligned}\label{eqborelint}\ee
 where $d(x,E_A(\lambda)x)$, or shortly $d(x,E_Ax)$, denotes integration with
 respect to the finite measure $\Delta\mapsto(x,E_A(\Delta)x)$;
 for continuous $g$ these reduce to \eqref{eqfAint} and \eqref{eqnA};
\item[{\rm (v)}] $g(A)$ depends only on the restriction of $g$ to $\sigma(A)$:
 if $g=h$ on $\sigma(A)$, then $g(A)=h(A)$;
\item[{\rm (vi)}] if $g\geq0$ on $\sigma(A)$, then $g(A)\geq0$, and
 $\Vert g(A)\Vert\leq\sup_{\lambda\in\sigma(A)}\vert g(\lambda)\vert$;
\item[{\rm (vii)}] $E_A(\Delta)=\chi_\Delta(A)$ for every Borel set $\Delta$,
 where $\chi_\Delta$ is the characteristic function of $\Delta$; in particular
 $E_\lambda=\chi_{(-\infty,\lambda]}(A)$, and $\chi_{\{\lambda\}}(A)$ is the
 orthogonal projection onto $\mathrm{Ker}(A-\lambda I)$;
\item[{\rm (viii)}] $g(A)$ commutes with every bounded linear (or, in the
 complex case, antilinear) operator that commutes with $A$.
\end{enumerate}
\end{proposition}

\begin{proof}
\emph{Existence.} Put $g(A):=T_g$, with $T_g$ as in \eqref{eqTg}, and
$\mu_x(\Delta)=(x,E_A(\Delta)x)$. Then $g(A)$ is self-adjoint, $\Phi_A$ is linear and, by Step~3 of the
proof of Proposition~\ref{propspmeas}, multiplicative. This is (ii). By \eqref{eqTg},
$(x,g(A)x)=\int_\R g\,d\mu_x$, and, by (ii),
\[
 \Vert g(A)x\Vert^2=(x,g(A)^2x)=(x,(g^2)(A)x)=\int_\R g^2\,d\mu_x .
\]
The first formula in \eqref{eqborelint} is a notation for the second one, which
determines $g(A)$ by Proposition~\ref{proporder}. This proves (iv).

(i) Let $g$ be continuous on $[m,M]$. Since $\mu_x$ is concentrated on $[m,M]$,
$\int_\R g\,d\mu_x$ is the Riemann--Stieltjes integral in \eqref{eqnA} for $f=g|_{[m,M]}$.
Hence $(x,T_gx)=(x,f(A)x)$ for all $x$, and $T_g=f(A)$ by Proposition~\ref{proporder}.

(iii) By (ii) and (iv), $\Vert g_n(A)x-g(A)x\Vert^2=\int_\R(g_n-g)^2\,d\mu_x$, and this
tends to $0$ by dominated convergence, because $\mu_x$ is finite.

\emph{Uniqueness.} If two maps satisfy (i)--(iii), the set of all
$g\in\mathcal B_b(\R)$ on which they coincide contains the bounded continuous functions,
by (i), and is closed under pointwise limits of uniformly bounded sequences, by (iii).
The smallest class of functions with these two properties is $\mathcal B_b(\R)$.

\emph{The remaining properties.} Items (v) and (vi) follow from (iv) and
$E_A(\R\setminus\sigma(A))=0$. The first statement in (vii) is the definition of
$E_A(\Delta)$ in the proof of Proposition~\ref{propspmeas}; the case $\Delta=\{\lambda\}$ is
Proposition~\ref{propjumps}(ii) combined with Proposition~\ref{propspmeas}. Item (viii)
follows from the corresponding property of $E_A$ in Proposition~\ref{propspmeas}, since
$g$ is a uniform limit of real linear combinations of characteristic functions and
$\Vert T_g\Vert\leq\Vert g\Vert_\infty$; for antilinear operators it is essential that these
coefficients are real.
\end{proof}

\begin{remark}
\begin{enumerate}
\item[(a)] By (v), one may equally well regard $\Phi_A$ as defined on the
 bounded Borel functions on $\sigma(A)$. In particular,
 $A=\int_{\sigma(A)}\lambda\,dE_A(\lambda)$, which is the spectral theorem for
 bounded self-adjoint operators, in the real as well as in the complex case.
\item[(b)] If $\h$ is complex, the calculus extends to bounded complex Borel
 functions by $g(A):=u(A)+i\,v(A)$ for $g=u+iv$, with $\bar g(A)=g(A)^*$. Then
 $g(A)$ still commutes with every linear operator commuting with $A$, but for an
 antilinear $C$ commuting with $A$ one has $Cg(A)=\bar g(A)C$
 (Theorem~\ref{thmanti}). In a real Hilbert space only real-valued functions are
 available.
\end{enumerate}
\end{remark}

\begin{proof}[Proof of Theorem~\ref{thmanti}]
(i) For $\sqrt A$ this is Theorem~\ref{thm:sqrt}, for $\vert A\vert$ and $A^\pm$
Propositions~\ref{propabs}(i) and~\ref{propApm}(i), for $E_\lambda$
Theorem~\ref{thmresid}(i), for $E_A(\Delta)$ Proposition~\ref{propspmeas}, and
for real-valued $g$ Proposition~\ref{propborel}(viii).

(ii) Let $g=u+iv$ with real-valued $u,v\in\mathcal B_b(\R)$. By (i), $C$ commutes
with $u(A)$ and $v(A)$. Since $C$ is antilinear, $C\,i=-i\,C$, and therefore
\[
 C\,g(A)=C\,u(A)+C\,i\,v(A)=u(A)\,C-i\,v(A)\,C=\bar g(A)\,C .
\]
Since $u(A)$ and $v(A)$ are self-adjoint, $\bar g(A)=u(A)-i\,v(A)=g(A)^*$.

(iii) By (ii), $g(A)\,C-C\,g(A)=\big(g(A)-\bar g(A)\big)C=2i\,v(A)\,C$, which
proves the first claim. If the range of $C$ is dense, then $v(A)C=0$ if and only
if $v(A)=0$, because $v(A)$ is continuous. By the last formula in
\eqref{eqborelint}, $v(A)=0$ if and only if
$\int_\R v^2\,d(x,E_Ax)=0$ for every $x\in\h$, that is, if and only if
$(x,E_A(N)x)=0$ for every $x$, where $N=\{\lambda\in\R: v(\lambda)\neq0\}$. Since
$E_A(N)$ is a projection, this means that $E_A(N)=0$.
\end{proof}
\subsection{Functoriality of the functional calculus}\label{secfunct}

Let $A\in L(\h)$ be self-adjoint and $f\in\mathcal B_b(\R)$. By
Proposition~\ref{propborel}(iv), $B:=f(A)$ is a bounded self-adjoint operator,
so it has its own Borel functional calculus $\Phi_B$, $g\mapsto g(B)$. We show
that $\Phi_B$ is obtained from $\Phi_A$ by composition with $f$. Throughout,
$m',M'$ denote the numbers \eqref{eqmM} for $B$:
\[
 m':=\inf_{\Vert x\Vert=1}(x,Bx),\qquad M':=\sup_{\Vert x\Vert=1}(x,Bx).
\]

We first record a consequence of \eqref{eqborelint}: \emph{if
$g,h\in\mathcal B_b(\R)$ agree outside a Borel set $N$ with $E_A(N)=0$, then
$g(A)=h(A)$.} Indeed, $(x,E_A(N)x)=0$ for every $x$, so the measure
$(x,E_Ax)$ does not charge $N$, and by Proposition~\ref{propborel}(ii),(iv),
$\Vert g(A)x-h(A)x\Vert^2=\int_\R(g-h)^2\,d(x,E_Ax)=0$.

\begin{lemma}\label{lemfunct}
The set $N:=\{\lambda\in\R:\ f(\lambda)\notin[m',M']\}$ satisfies $E_A(N)=0$.
\end{lemma}

\begin{proof}
For $k\geq1$ let $N_k:=\{\lambda:\ f(\lambda)<m'-1/k\}$, a Borel set.
Suppose $E_A(N_k)\neq0$ and take a unit vector $x$ with $E_A(N_k)x=x$. Then
$(x,E_A(\R\setminus N_k)x)=\Vert(I-E_A(N_k))x\Vert^2=0$, so the probability
measure $(x,E_Ax)$ is concentrated on $N_k$, and \eqref{eqborelint} gives
\[
 (x,Bx)=\int_{N_k}f\,d(x,E_Ax)\leq m'-1/k<m',
\]
contradicting the definition of $m'$. Hence $E_A(N_k)=0$ for all $k$. Since
$\{f<m'\}=\bigcup_kN_k$ is an increasing union, countable additivity of $E_A$
gives $E_A(\{f<m'\})x=\lim_kE_A(N_k)x=0$ for every $x$. In the same way
$E_A(\{f>M'\})=0$, and $N$ is the union of these two sets.
\end{proof}

\begin{proposition}[Functoriality]\label{propfunct}
Let $A\in L(\h)$ be self-adjoint and $f\in\mathcal B_b(\R)$. Then
\be g\big(f(A)\big)=(g\circ f)(A)\qquad\text{for every }g\in\mathcal B_b(\R).
\label{eqfunct}\ee
\end{proposition}

\begin{proof}
Put $B=f(A)$ and $\Psi(g):=(g\circ f)(A)$ for $g\in\mathcal B_b(\R)$; this is
well defined, since $g\circ f$ is a bounded Borel function. By the uniqueness
in Proposition~\ref{propborel}, applied to $B$ (with $m',M'$ in place of
$m,M$), it suffices to show that $\Psi$ has properties (i)--(iii) of that
proposition; then $\Psi=\Phi_B$, which is \eqref{eqfunct}.

(ii) Composition with $f$ preserves linear combinations and products:
$(\alpha g_1+\beta g_2)\circ f=\alpha\,g_1\circ f+\beta\,g_2\circ f$ and
$(g_1g_2)\circ f=(g_1\circ f)(g_2\circ f)$. Hence $\Psi$ is linear and
multiplicative, because $\Phi_A$ is.

(iii) If $\sup_n\Vert g_n\Vert_\infty<\infty$ and $g_n\to g$ pointwise on $\R$,
then $\sup_n\Vert g_n\circ f\Vert_\infty<\infty$ and $g_n\circ f\to g\circ f$
pointwise on $\R$. By Proposition~\ref{propborel}(iii) for $A$,
$\Psi(g_n)x\to\Psi(g)x$ for every $x\in\h$.

(i) Let $g\in\mathcal B_b(\R)$ be continuous on $[m',M']$. We must show that
$\Psi(g)$ equals the operator $g(B)$ of Proposition~\ref{propcont} (for $B$)
associated with $g|_{[m',M']}$. Let $N$ be as in Lemma~\ref{lemfunct}, and
define $\tilde f:=f$ on $\R\setminus N$ and $\tilde f:=m'$ on $N$. Then
$\tilde f\in\mathcal B_b(\R)$ takes values in $[m',M']$, and for every
$h\in\mathcal B_b(\R)$ the functions $h\circ f$ and $h\circ\tilde f$ agree
outside $N$; by the observation preceding Lemma~\ref{lemfunct},
\be (h\circ f)(A)=(h\circ\tilde f)(A)\qquad(h\in\mathcal B_b(\R)).
\label{eqftilde}\ee
For a real polynomial $p(t)=\sum_{j=0}^n c_jt^j$, property (ii) for $A$ and
$1(A)=I$ give $p(B)=\sum_jc_jf(A)^j=\sum_jc_j(f^j)(A)=(p\circ f)(A)$, where
$p(B)$ is the polynomial \eqref{eqpA} in $B$. (Here $p\circ f$ is bounded,
since $f$ is.) Now choose, by the Weierstrass theorem, real polynomials $p_n$
with $p_n\to g$ uniformly on $[m',M']$. On the one hand,
$p_n(B)\to g(B)$ in operator norm by Proposition~\ref{propcont}. On the other
hand, since $\tilde f$ takes values in $[m',M']$, $p_n\circ\tilde f\to
g\circ\tilde f$ uniformly on $\R$, hence boundedly and pointwise, so
$(p_n\circ\tilde f)(A)x\to(g\circ\tilde f)(A)x$ for every $x$, by
Proposition~\ref{propborel}(iii). Using \eqref{eqftilde} twice,
\[
 \begin{aligned}
 g(B)x&=\lim_np_n(B)x=\lim_n(p_n\circ f)(A)x=\lim_n(p_n\circ\tilde f)(A)x\\
 &=(g\circ\tilde f)(A)x=(g\circ f)(A)x=\Psi(g)x
 \end{aligned}
\]
for every $x\in\h$. Thus $\Psi$ satisfies (i), and the proof is complete.
\end{proof}

\begin{remark}\label{remfunct}
\begin{enumerate}
\item[(a)] The detour through $\tilde f$ is needed because $f$ may take values
 outside $[m',M']$, even on $\sigma(A)$, on a set that $E_A$ does not see
 (for instance at a single point of $\sigma(A)$ that is not an eigenvalue).
 On such a set the polynomials $p_n$ need not converge to $g$, and
 $p_n\circ f$ need not be uniformly bounded.
\item[(b)] Taking $g=\chi_\Delta$ in \eqref{eqfunct} and using
 Proposition~\ref{propborel}(vii) for $B$ and for $A$ gives
 $E_{f(A)}(\Delta)=E_A(f^{-1}(\Delta))$ for every Borel set $\Delta$: the
 spectral measure of $f(A)$ is the image of $E_A$ under $f$ -- see Corollary~\ref{corpush}.
\end{enumerate}
\end{remark}
\subsection{Pushforward of spectral measures}\label{secpush}

For a bounded self-adjoint operator $B$ we write, as in
Section~\ref{secborel}, $E_B$ for its spectral measure on $\mathcal B(\R)$
(Proposition~\ref{propspmeas}). Let $A\in L(\h)$ be self-adjoint and
$f\in\mathcal B_b(\R)$, so that $f(A)$ is bounded and self-adjoint
(Proposition~\ref{propborel}(iv)). For a Borel set $\Delta\subset\R$ put
\[
 f^{-1}(\Delta):=\{\lambda\in\R:\ f(\lambda)\in\Delta\};
\]
this is a Borel set because $f$ is a Borel function. The functoriality of the
calculus (Proposition~\ref{propfunct}) translates into a statement about
spectral measures.

\begin{corollary}[Pushforward of the spectral measure]\label{corpush}
Let $A\in L(\h)$ be self-adjoint and $f\in\mathcal B_b(\R)$. Then
\be E_{f(A)}(\Delta)=E_A\big(f^{-1}(\Delta)\big)\qquad\text{for every Borel set }
\Delta\subset\R.\label{eqpush}\ee
In other words, $E_{f(A)}=E_A\circ f^{-1}$ is the image (pushforward) of $E_A$
under $f$.
\end{corollary}

\begin{proof}
Since $f(\lambda)\in\Delta$ if and only if $\lambda\in f^{-1}(\Delta)$, we have
$\chi_\Delta\circ f=\chi_{f^{-1}(\Delta)}$. Hence, by
Proposition~\ref{propborel}(vii) applied to $f(A)$, then
Proposition~\ref{propfunct} with $g=\chi_\Delta$, and finally
Proposition~\ref{propborel}(vii) applied to $A$,
\[
 E_{f(A)}(\Delta)=\chi_\Delta\big(f(A)\big)=(\chi_\Delta\circ f)(A)
 =\chi_{f^{-1}(\Delta)}(A)=E_A\big(f^{-1}(\Delta)\big).\qedhere
\]
\end{proof}

\begin{remark}\label{rempush}
\begin{enumerate}
\item[(a)] \emph{Resolution of the identity of $f(A)$.} With
 $\Delta=(-\infty,\mu]$, \eqref{eqpush} gives the resolution of the identity
 $\{E^{f(A)}_\mu\}$ of $f(A)$ (Theorem~\ref{thmresid}) directly in terms of
 $E_A$:
 \[
  E^{f(A)}_\mu=E_A\big(\{\lambda\in\R:\ f(\lambda)\leq\mu\}\big)\qquad(\mu\in\R).
 \]
\item[(b)] \emph{Scalar measures.} For every $x\in\h$, the finite measure
 $(x,E_{f(A)}x)$ is the image of $(x,E_Ax)$ under $f$. Combined with
 \eqref{eqborelint} and \eqref{eqfunct}, this is the change-of-variables
 formula
 \[
  \begin{aligned}
  \int_\R g\,d(x,E_{f(A)}x)&=\big(x,g(f(A))x\big)=\big(x,(g\circ f)(A)x\big)\\
  &=\int_\R(g\circ f)\,d(x,E_Ax)\qquad(g\in\mathcal B_b(\R)).
  \end{aligned}
 \]
\item[(c)] \emph{Where $f$ takes its values.} Since
 $E_{f(A)}(\R\setminus\sigma(f(A)))=0$ (Proposition~\ref{propspmeas}),
 \eqref{eqpush} gives
 $E_A\big(\{\lambda:\ f(\lambda)\notin\sigma(f(A))\}\big)=0$: up to a set not
 seen by $E_A$, $f$ maps $\R$ into $\sigma(f(A))$. Since
 $\sigma(f(A))\subset[m',M']$ (with $m',M'$ as in Subsection~\ref{secfunct}), this sharpens Lemma~\ref{lemfunct}.
\item[(d)] \emph{Example.} Let $f=\chi_{\Delta_0}$ for a Borel set $\Delta_0$,
 so that $P:=f(A)=E_A(\Delta_0)$ is an orthogonal projection. Then
 $f^{-1}(\Delta)$ is $\emptyset$, $\R\setminus\Delta_0$, $\Delta_0$ or $\R$,
 according as $\Delta$ contains neither, only $0$, only $1$, or both of the
 points $0,1$. By \eqref{eqpush}, $E_P(\Delta)$ is correspondingly $0$,
 $I-P$, $P$ or $I$; that is, $E_P$ is concentrated on $\{0,1\}$, with
 $E_P(\{0\})=I-P$ and $E_P(\{1\})=P$, as it should be.
\end{enumerate}
\end{remark}

\appendix
\renewcommand{\thetheorem}{\thesection.\arabic{theorem}}
\renewcommand{\theequation}{\thesection.\arabic{equation}}

\section{The dual of a pre-Hilbert space as its completion}\label{appA}

The usual way to complete a pre-Hilbert space is the construction, valid for
every metric space, by equivalence classes of Cauchy sequences. In this
appendix we describe a more economical route: the completion of a real pre-Hilbert space $\h$ is its dual $\h^*$.
Completeness then comes for free, since the dual of every normed space is a
Banach space, and the Riesz representation theorem does the rest. The
statement is folklore,%
\footnote{It is stated, without proof, in the French Wikipedia article
\emph{Espace pr\'ehilbertien}.}
but we have not found it with a proof in the standard textbooks, so we
include one.

Throughout this appendix $\h$ is a \emph{real} pre-Hilbert space, $\h^*$ is
its dual with the norm of Subsection~\ref{subsecriesz}, and
$f_z\in\h^*$ is the functional \eqref{eqfz}, $f_z(x)=(z,x)$. We write
\[
 J:\h\to\h^*,\qquad Jz:=f_z .
\]
By Lemma~\ref{lemrieszpre}, $J$ is a linear isometry, and by
Proposition~\ref{proprieszchar} it is surjective if and only if $\h$ is
complete.

\subsection{Two auxiliary results}

\begin{theorem}[Extension of bounded linear maps]\label{thmextA}
Let $V$ be a normed space, $W\subseteq V$ a dense linear subspace, $Z$ a
Banach space, and $T:W\to Z$ a bounded linear map. Then there is a unique
bounded linear map $\hat T:V\to Z$ with $\hat T|_W=T$, and
$\Vert\hat T\Vert=\Vert T\Vert$.
\end{theorem}

\begin{proof}
See \cite[Lemma~3.12, p.~22]{mug}; the proof is the same for real and
complex scalars.
\end{proof}

\begin{lemma}\label{lemPhi}
Let $\K$ be a real Hilbert space and $D\subseteq\K$ a dense linear subspace.
For $x\in\K$ let $\Phi(x)\in D^*$ be the restriction to $D$ of $y\mapsto(x,y)$:
\be \Phi(x)(y)=(x,y)\qquad(x\in\K,\ y\in D).\label{eqPhi}\ee
Then $\Phi:\K\to D^*$ is a linear isometric bijection.
\end{lemma}

\begin{proof}
Clearly $\Phi(x)$ is linear and $\Phi$ is linear in $x$. By the
Cauchy--Bunyakovsky--Schwarz inequality, $\vert\Phi(x)(y)\vert\leq\Vert
x\Vert\,\Vert y\Vert$, so $\Phi(x)\in D^*$ and $\Vert\Phi(x)\Vert\leq\Vert
x\Vert$. Conversely, if $x\neq0$, choose $y_n\in D$ with $y_n\to x$; then
$\Phi(x)(y_n)/\Vert y_n\Vert=(x,y_n)/\Vert y_n\Vert\to\Vert x\Vert$, so
$\Vert\Phi(x)\Vert=\Vert x\Vert$. Thus $\Phi$ is isometric, hence injective.

Let $f\in D^*$. By Theorem~\ref{thmextA} (with $Z=\R$), $f$ has an
extension $\hat f\in\K^*$. By the Riesz representation theorem
(Theorem~\ref{thmriesz}) there is $x\in\K$ with $\hat f(y)=(x,y)$ for all
$y\in\K$. Restricting to $y\in D$ gives $f=\Phi(x)$, so $\Phi$ is surjective.
\end{proof}

\subsection{The dual as the completion}

\begin{theorem}\label{thmdualcompl}
Let $\h$ be a real pre-Hilbert space. There is a unique scalar product
$(\cdot,\cdot)_*$ on $\h^*$ such that
\be (Jx,Jy)_*=(x,y)\quad(x,y\in\h)\qquad\text{and}\qquad
(f,f)_*=\Vert f\Vert^2\quad(f\in\h^*).\label{eqdualsp}\ee
With this scalar product $\h^*$ is a Hilbert space, and $J(\h)$ is dense in
$\h^*$. Thus $(\h^*,J)$ is a completion of $\h$.
\end{theorem}

\begin{proof}
Let $\K$ be the closure of $J(\h)$ in $\h^*$. Being closed in the Banach
space $\h^*$, $\K$ is complete.

\emph{Step 1: a scalar product on $\K$.} On $J(\h)$ put
$b(Jx,Jy):=(x,y)$; this is well defined since $J$ is injective, it is
bilinear and symmetric, and $\vert b(u,v)\vert\leq\Vert u\Vert\,\Vert v\Vert$,
$b(u,u)=\Vert u\Vert^2$, since $J$ is isometric. For $u,v\in\K$ choose
$u_n,v_n\in J(\h)$ with $u_n\to u$, $v_n\to v$. Then
\[
 \vert b(u_n,v_n)-b(u_k,v_k)\vert\leq\Vert u_n-u_k\Vert\,\Vert v_n\Vert
 +\Vert u_k\Vert\,\Vert v_n-v_k\Vert\to0,
\]
so $(u,v)_*:=\lim_nb(u_n,v_n)$ exists; the same estimate shows that it does
not depend on the chosen sequences. Passing to the limit, $(\cdot,\cdot)_*$
is bilinear and symmetric on $\K$, $(u,u)_*=\lim\Vert u_n\Vert^2=\Vert
u\Vert^2$, and $(Jx,Jy)_*=(x,y)$. Hence $\K$ is a Hilbert space whose norm is
the norm of $\h^*$, and $J(\h)$ is dense in $\K$.

\emph{Step 2: $\K=\h^*$.} We first note that
\be (k,Jy)_*=k(y)\qquad(k\in\K,\ y\in\h).\label{eqkJy}\ee
Indeed, for $k=Jx$ both sides equal $(x,y)$, and both sides are continuous
in $k\in\K$ (the right-hand side because $\vert k(y)\vert\leq\Vert
k\Vert\,\Vert y\Vert$); since $J(\h)$ is dense in $\K$, \eqref{eqkJy}
follows. Now let $f\in\h^*$. Define $\varphi$ on the dense subspace
$D:=J(\h)$ of $\K$ by $\varphi(Jy):=f(y)$; it is linear and bounded, with
$\Vert\varphi\Vert=\Vert f\Vert$, because $J$ is a linear isometry. By
Lemma~\ref{lemPhi} there is $k\in\K$ with $\varphi(Jy)=(k,Jy)_*$ for all
$y\in\h$, that is, by \eqref{eqkJy}, $f(y)=k(y)$ for all $y$. Hence
$f=k\in\K$, and $\K=\h^*$.

Uniqueness of $(\cdot,\cdot)_*$: a scalar product is determined by its norm
through the polarization identity $(f,g)_*=\frac14(\Vert f+g\Vert^2-\Vert
f-g\Vert^2)$.
\end{proof}

\begin{corollary}\label{cordualcompl}
Let $\hat\h$ be any Hilbert space containing $\h$ as a dense subspace, with
the scalar product of $\h$ extended to $\hat\h$. Then
\[
 \Phi:\hat\h\to\h^*,\qquad\Phi(x)(y)=(x,y)\quad(x\in\hat\h,\ y\in\h),
\]
is a linear isometric bijection extending $J$; it is unitary for the scalar
product \eqref{eqdualsp}. In particular, any two completions of $\h$ are
unitarily equivalent by a map that is the identity on $\h$.
\end{corollary}

\begin{proof}
Lemma~\ref{lemPhi} with $\K=\hat\h$ and $D=\h$ shows that $\Phi$ is a linear
isometric bijection, and $\Phi(x)=Jx$ for $x\in\h$ by definition. A linear
isometry between real Hilbert spaces preserves scalar products by
polarization. If $\hat\h_1,\hat\h_2$ are two completions, with maps
$\Phi_1,\Phi_2$, then $\Phi_2^{-1}\Phi_1:\hat\h_1\to\hat\h_2$ is unitary and
equals the identity on $\h$.
\end{proof}

\begin{remark}\label{remdualcompl}
\begin{enumerate}
\item[(a)] Theorem~\ref{thmdualcompl} and Proposition~\ref{proprieszchar}
 together say: $\h$ is a Hilbert space if and only if $J(\h)=\h^*$, and in
 general $\h^*$ is the closure of $J(\h)$.
\item[(b)] For a complex pre-Hilbert space the same argument works, but
 the map $J$ is antilinear by Lemma~\ref{lemrieszpre}(iii), and the scalar product on
 $\h^*$ satisfies $(Jx,Jy)_*=\overline{(x,y)}=(y,x)$. Thus $\h^*$ is then a
 completion of the complex conjugate space $\bar\h$ rather than of $\h$.
\end{enumerate}
\end{remark}
\section{Cauchy product of absolutely convergent series in a Banach algebra}\label{appB}

For completeness we prove the theorem on Cauchy products used in
Section~\ref{secsqrt}. The proof is the classical one for scalar series,
with the absolute value replaced by the norm. Recall that a (real or complex)
\emph{Banach algebra} is an algebra $\mathcal A$ over $\mathbb F$ with a norm
in which it is complete and which is submultiplicative:
$\Vert xy\Vert\leq\Vert x\Vert\,\Vert y\Vert$ for all $x,y\in\mathcal A$.
The example we need is $\mathcal A=L(\h)$ with the operator norm, for a real
or complex Hilbert space $\h$.

\begin{theorem}\label{thmcauchy}
Let $\mathcal A$ be a Banach algebra, and let $\sum_{n\geq0}a_n$ and
$\sum_{n\geq0}b_n$ be absolutely convergent series in $\mathcal A$, that is,
$\alpha:=\sum_{n=0}^\infty\Vert a_n\Vert<\infty$ and
$\beta:=\sum_{n=0}^\infty\Vert b_n\Vert<\infty$. Put
\[
 c_n:=\sum_{k=0}^{n}a_kb_{n-k}\qquad(n\geq0).
\]
Then $\sum_{n\geq0}c_n$ is absolutely convergent, and
\be \sum_{n=0}^{\infty}c_n=\Big(\sum_{n=0}^{\infty}a_n\Big)
\Big(\sum_{n=0}^{\infty}b_n\Big).\label{eqcauchyprod}\ee
\end{theorem}

\begin{proof}
An absolutely convergent series in a Banach space converges, since its
partial sums form a Cauchy sequence. Let
\[
 s_N:=\sum_{k=0}^{N}a_k,\qquad t_N:=\sum_{\ell=0}^{N}b_\ell,\qquad
 C_N:=\sum_{n=0}^{N}c_n,
\]
and let $s:=\lim s_N$, $t:=\lim t_N$.

\emph{Absolute convergence.} By the triangle inequality and
submultiplicativity,
\[
 \sum_{n=0}^{N}\Vert c_n\Vert\leq\sum_{n=0}^{N}\sum_{k=0}^{n}\Vert a_k\Vert\,\Vert b_{n-k}\Vert
 =\sum_{\substack{k,\ell\geq0\\ k+\ell\leq N}}\Vert a_k\Vert\,\Vert b_\ell\Vert
 \leq\alpha\beta .
\]
The partial sums of $\sum\Vert c_n\Vert$ are therefore increasing and
bounded, so $\sum_n\Vert c_n\Vert<\infty$.

\emph{The sum.} Expanding the product of two finite sums,
\[
 s_Nt_N=\sum_{0\leq k,\ell\leq N}a_kb_\ell=C_N+R_N,\qquad
 R_N:=\sum_{\substack{0\leq k,\ell\leq N\\ k+\ell>N}}a_kb_\ell ,
\]
because $C_N$ is the sum of the terms $a_kb_\ell$ with $k+\ell\leq N$. Let
$\varepsilon>0$ and choose $K$ with $\sum_{k\geq K}\Vert a_k\Vert<\varepsilon$
and $\sum_{\ell\geq K}\Vert b_\ell\Vert<\varepsilon$. If $N\geq2K$ and
$k+\ell>N$, then $k\geq K$ or $\ell\geq K$. Hence, for $N\geq2K$,
\[
 \Vert R_N\Vert\leq\sum_{\substack{0\leq k,\ell\leq N\\ k+\ell>N}}\Vert a_k\Vert\,\Vert b_\ell\Vert
 \leq\Big(\sum_{k\geq K}\Vert a_k\Vert\Big)\beta+\alpha\Big(\sum_{\ell\geq K}\Vert b_\ell\Vert\Big)
 <\varepsilon(\alpha+\beta).
\]
Thus $R_N\to0$. Since multiplication is continuous
($\Vert s_Nt_N-st\Vert\leq\Vert s_N-s\Vert\,\Vert t_N\Vert+\Vert s\Vert\,\Vert t_N-t\Vert$),
$s_Nt_N\to st$, and therefore $C_N=s_Nt_N-R_N\to st$, which is
\eqref{eqcauchyprod}.
\end{proof}

\begin{remark}\label{remcauchy}
In Section~\ref{secsqrt} the theorem is applied in $\mathcal A=L(\h)$ to
$a_n=p_nS^n$, $b_n=q_nS^n$ with real (or complex) scalars
$p_n,q_n$ and a fixed operator $S$; then
$c_n=\big(\sum_{k=0}^np_kq_{n-k}\big)S^n$, so the operator identity
reduces to an identity between the scalar coefficients. Neither
commutativity of $\mathcal A$ nor a unit element is needed in
Theorem~\ref{thmcauchy}; the order of the factors in $c_n$ only has to match
the order in \eqref{eqcauchyprod}.
\end{remark}


\begin{thebibliography}{99}

\bibitem{heisenberg1925}
Heisenberg, W. \"Uber quantentheoretische Umdeutung kinematischer und
mechanischer Beziehungen. \emph{Z.~Phys.} \textbf{1925}, \emph{33}, 879--893.

\bibitem{bornjordan1925}
Born, M.; Jordan, P. Zur Quantenmechanik. \emph{Z.~Phys.} \textbf{1925},
\emph{34}, 858--888.

\bibitem{schrodinger1926}
Schr\"odinger, E. Quantisierung als Eigenwertproblem (Vierte Mitteilung).
\emph{Ann.\ Phys.} \textbf{1926}, \emph{81}, 109--139.

\bibitem{born1926}
Born, M. Zur Quantenmechanik der Sto\ss vorg\"ange. \emph{Z.~Phys.}
\textbf{1926}, \emph{37}, 863--867.

\bibitem{birkhoffvn1936}
Birkhoff, G.; von Neumann, J. The logic of quantum mechanics.
\emph{Ann.\ Math.} \textbf{1936}, \emph{37}, 823--843.

\bibitem{soler1995}
Sol\`er, M.P. Characterization of Hilbert spaces by orthomodular spaces.
\emph{Commun.\ Algebra} \textbf{1995}, \emph{23}, 219--243.

\bibitem{stueckelberg1960}
Stueckelberg, E.C.G. Quantum theory in real Hilbert space.
\emph{Helv.\ Phys.\ Acta} \textbf{1960}, \emph{33}, 727--752.

\bibitem{hestenes}
Hestenes, D. Quantum mechanics of the electron particle-clock. \emph{arXiv}
\textbf{2019}, arXiv:1910.10478.

\bibitem{morettioppio2017}
Moretti, V.; Oppio, M. Quantum theory in real Hilbert space: How the complex
Hilbert space structure emerges from Poincar\'e symmetry.
\emph{Rev.\ Math.\ Phys.} \textbf{2017}, \emph{29}, 1750021.

\bibitem{moretti}
Moretti, V.; Oppio, M. Quantum theory in quaternionic Hilbert space: How
Poincar\'e symmetry reduces the theory to the standard complex one.
\emph{Rev.\ Math.\ Phys.} \textbf{2019}, \emph{31}, 1950013.

\bibitem{khrennikov}
Khrennikov, A. \emph{Information Dynamics in Cognitive, Psychological, Social
and Anomalous Phenomena}; Springer: Dordrecht, The Netherlands, 2004.

\bibitem{cuesta2025}
Fern\'andez Cuesta, J.A.; Piazzai, M.; Rivieccio, U. Quantum logics in
cognition: A proposal. \emph{Synthese} \textbf{2025}, \emph{206}, 25.
https://doi.org/10.1007/s11229-025-05090-8.

\bibitem{jadczyk}
Jadczyk, A. Fundamental symmetries in Krein spaces. \emph{arXiv}
\textbf{2026}, arXiv:2611.34260.

\bibitem{abs1964}
Atiyah, M.F.; Bott, R.; Shapiro, A. Clifford modules. \emph{Topology}
\textbf{1964}, \emph{3} (Suppl.~1), 3--38.

\bibitem{atiyahreality}
Atiyah, M.F. K-theory and reality. \emph{Q.~J. Math.} \textbf{1966},
\emph{17}, 367--386.

\bibitem{reed}
Reed, M.; Simon, B. \emph{Methods of Modern Mathematical Physics. I:
Functional Analysis}, revised and enlarged ed.; Academic Press: New York, NY,
USA, 1980.

\bibitem{Simon}
Simon, B. \emph{Operator Theory. A Comprehensive Course in Analysis, Part~4};
American Mathematical Society: Providence, RI, USA, 2015.

\bibitem{hunter}
Hunter, J.K.; Nachtergaele, B. \emph{Applied Analysis}; World Scientific:
Singapore, 2001. Available online:
\url{https://www.math.ucdavis.edu/~hunter/book/pdfbook.html} (accessed on 11
December 2026).

\bibitem{Nonnenmacher}
Nonnenmacher, S. Introduction to Spectral Theory. Lecture Notes,
Universit\'e Paris-Saclay, 2023 (based on an earlier version by
K.~Pankrashkin). Available online:
\url{https://www.imo.universite-paris-saclay.fr/~nonnenma/enseign/Spectral%20Theory%202023%20chap1-8.pdf}
(accessed on 11 December 2026).

\bibitem{dixmier}
Dixmier, J. \emph{Von Neumann Algebras}; North-Holland: Amsterdam, The
Netherlands, 1981.

\bibitem{goodrich}
Goodrich, R.K. The spectral theorem for real Hilbert space. \emph{Acta Sci.\
Math.\ (Szeged)} \textbf{1972}, \emph{33}, 123--127.

\bibitem{vasilescu}
Vasilescu, F.-H. Normal operators in real and quaternionic Hilbert spaces.
\emph{arXiv} \textbf{2021}, arXiv:2103.16266.

\bibitem{li}
Li, B. \emph{Real Operator Algebras}; World Scientific: Singapore, 2003.

\bibitem{haase}
Haase, M. The functional calculus approach to the spectral theorem.
\emph{arXiv} \textbf{2020}, arXiv:2003.06130.

\bibitem{lus}
Lusternik, L.A.; Sobolev, V.I. \emph{Elements of Functional Analysis};
Wiley: New York, NY, USA, 1974.

\bibitem{krey}
Kreyszig, E. \emph{Introductory Functional Analysis with Applications};
Wiley: New York, NY, USA, 1978.

\bibitem{pet}
Pedersen, G.K. \emph{Analysis Now}; Springer: New York, NY, USA, 1989.

\bibitem{mug}
M\"uger, M. Introduction to Functional Analysis. Lecture Notes, Radboud
University Nijmegen, 2024. Available online:
\url{https://www.math.ru.nl/~mueger/functionalanalysis.pdf} (accessed on 11
December 2026).

\bibitem{bourbaki}
Bourbaki, N. \emph{Topological Vector Spaces. Chapters 1--5}; Springer:
Berlin, Germany, 2003.

\bibitem{knapp}
Knapp, A.W. \emph{Basic Real Analysis}, digital 2nd ed.; Available online:
\url{https://www.math.stonybrook.edu/~aknapp/download/b2-realanal-inside.pdf}
(accessed on 11 December 2026).

\bibitem{halmos}
Halmos, P.R. \emph{A Hilbert Space Problem Book}; Springer: New York, NY,
USA, 1974.

\bibitem{conway}
Conway, J.B. \emph{A Course in Functional Analysis}; Springer: New York, NY,
USA, 1985.

\bibitem{kantorovich}
Kantorovich, L.V.; Akilov, G.P. \emph{Functional Analysis}, 2nd ed.;
Pergamon Press: Oxford, UK, 1982.

\bibitem{schmudgen}
Schm\"udgen, K. \emph{Unbounded Self-adjoint Operators on Hilbert Space};
Springer: Dordrecht, The Netherlands, 2012.

\end{thebibliography}
\end{document}